\documentclass[11pt,a4paper]{article}

\usepackage{amsmath,amssymb,amsthm,mathrsfs,dsfont,calc,textcomp,xcolor,bbm,xspace,nicefrac,stmaryrd,arcs,listings}

\usepackage[numbers]{natbib}
\usepackage{hyperref}

\newcommand{\R}{\mathbb{R}}

\newcommand{\Q}{\mathbb{Q}}

\DeclareMathOperator{\Exp}{Exp}

\renewcommand{\P}{\mathbb{P}}
\newcommand{\E}{\mathbb{E}}

\newcommand{\cF}{\mathcal{F}}
\newcommand{\cG}{\mathcal{G}}
\newcommand{\ind}[1]{\mathbf{1}_{\{#1\}}}

\numberwithin{equation}{section}

\newtheorem{theorem}{Theorem}[section]
\newtheorem{lemma}[theorem]{Lemma}
\newtheorem{proposition}[theorem]{Proposition}
\newtheorem{corollary}[theorem]{Corollary}

\theoremstyle{definition}
\newtheorem{definition}[theorem]{Definition}
\newtheorem{assumption}[theorem]{Assumption}

\theoremstyle{remark}
\newtheorem{remark}[theorem]{Remark}

\begin{document}
\title{Symmetric multiplayer preemption games for Diffusions with absolutely continuous and singular stopping.}

\author{Sören Christensen\footnote{Kiel University, Department of Mathematics, Kiel, Germany, email: christensen@math.uni-kiel.de } and Facundo Oliú \footnote{Kiel University, Department of Mathematics, Kiel, Germany, email: facundo.oliu@cut.edu.uy} \footnote{Ingeniería Forestal, Centro Universitario de Tacuarembó, Universidad de la República, Tacuarembó, Uruguay}}

\date{\today}

\maketitle

\begin{abstract}
We study a class of symmetric continuous-time multi-player preemption games. 
Players observe a diffusion process and compete to stop first. 
In a symmetric mixed Markov equilibrium, each player stops with a state-dependent intensity, and the first stopping time induces a killed diffusion for the observed state process. In a first mover takes it all setting, with negligible inversion cost, we focus on building non-trivial families of equilibrium. The proposed method consists, first of choosing a non-randomization region (which could be empty), subsequently we construct a symmetric equilibrium with a state-dependent stopping rate outside this region and a local-time component on its boundary. In several dimensions, the intensity at the boundary is determined by the jump in the normal derivative of the equilibrium value.
\end{abstract}




\vspace{1em}  

\medskip 


\maketitle

\section{Introduction}

 Stopping problems with leader advantage offer a versatile framework for addressing
many economic and financial irreversible decision problems with applications ranging from irreversible investment \cite{anderson2010preemption} and market entry \cite{steg2023strategic}, technology adoption \cite{fudenberg1985preemption}, innovation races \cite{tan2025strategic}, sociology \cite{perc2010heterogeneous}, and even war \cite{shapley1949note}.
These problems have been extensively studied in the literature in a stochastic setting, see for example \cite{boyarchenko2014preemption,fudenberg1985preemption,moscarini2010competitive,steg2015symmetric, thijssen2012symmetric,hopenhayn2011preemption} (in particular, the last one mentioned has a extensive historical review of the topic). 

In many cases, to avoid a trivial equilibrium where both players stop immediately, a non-negligible inversion cost has been given  or the space state has been divided in preemption and attrition zones,  and in particular, the theory of subgames has been used to work with simultaneous stopping (see for example \cite{argenziano2014clustering,RiedelSteg2017}). When none of these are assumed and there is a strict first mover advantage most of the equilibrium strategies given in the literature degenerate into immediate stopping (see \cite[Subsection 3.1]{hendricks1988war} for example).


With this problem in mind, the focus of this manuscript, for a given positive discount $r>0$, is to find non-trivial equilibrium strategies when there is a strict first-mover advantage in the form of \emph{the winner takes all} and a zero inversion cost. 

Roughly speaking, the family of equilibria we propose are uniquely determined once we fix an open set $B,$ called \emph{non-randomization set}. To be more specific, once $B$ is given, a player will stop when an increasing adapted function $\Gamma_t$ (common to all players) called \emph{admissible rate}, reaches their own private randomizing device. The function $\Gamma_t$ will increase with absolutely continuous rate in the interior of $B^c$ and with local times at $\partial B$ (which can be empty). Moreover, in equlibria, we provide conditions for uniqueness for $\Gamma_t$ once $B$ is fixed.

Thus, first we work with strategies defined by absolutely continuous killing intensity (in other words, when $B$ is empty), based on indifference principle (see \cite{dixiti1994investment} for an economical interpretation), we   characterize them with a HJB equation  and give conditions for uniqueness in that set of strategies.
 Second, in a one-dimensional setting, 
with similar techniques as \cite{hendricks1988war}, we characterize strategies given when the players randomize only in countable separated-many intervals to get a greater value. Finally, in a multidimensional setting, we build similar equilibrium strategies when players  randomize  outside the bounded component defined by a compact manifold of co-dimension $1$ without boundary. Our approach is rooted in the potential theory of diffusion processes and in the theory of optimal stopping, especially the study of killed diffusions, Green operators, and excessive functions; see, for example, Nagasawa \cite{Nagasawa1993}, Pinsky \cite{Pinsky1995}, Salminen \cite{salminen1985optimal}, and more recent related work such as \cite{cetin2024minimal,lempa2024diffusion}.

When the number of players is $2$, the setting can be seen as a particular case of \cite{steg2018preemption} where we provide and characterize new non-degenerate strategies in a symmetric, multidimensional-setting when there is a first-mover advantage. 


The remainder of the paper  is organized as follows. In Section \ref{sec:model} we define the setting and present the main Theorems, where we give different families of equilibrium strategies based on the indifference principle and give conditions for uniqueness. 

In Section \ref{S:densitykilling}, the main objective is study a general characterization of equilibria, Theorem \ref{T:VerificationRandomizedclock}, and then use it to study equilibrium strategies for absolutely continuous killing rates. 

 In Section \ref{S:ONEDIMENSIONALMIXED}, the focus is the characterization of one dimensional equilibria when the randomization device is not absolutely continuous and only acts in a not-necessarily bounded nor connected region. The results can be summarized in Theorem \ref{T:MULTIDIMENSIONALEQUILIBRIUM}. As mentioned in Remark \ref{R:onedimensionalextension}, the assumptions given are sufficient but could be relaxed, at least in the driftless case, in this one dimensional setting.

 In Section \ref{S:MULTIDIMENSIONALMIXED}, we use the ideas of the previous Section and apply it to a multidimensional case. That is, we fix a connected bounded open region where players do not randomize and construct an equilibrium from there (Theorem \ref{T:MULTIDIMENSIONALEQUILIBRIUM}). In this case,
 as we need to use It\^{o} formula for a function not differentiable in a manifold of co-dimension $1$, we use a localized version of the formula given in \cite{Peskir2007}.
The main purpose is not only the construction of equilibrium strategies, but also to show, once the sets of randomization are fixed and we assume enough regularity for the value given by the strategies, that uniqueness is guaranteed.

Finally, in Section \ref{S:examples}, we present four examples. In the first and second example, we work with a three dimensional Brownian motion and compare the values given by absolutely and non-absolutely continuous killing density. In the third example, we study a $3$-player preemption game for a one dimensional diffusion with reward is $e^{\alpha x}$ and give general conditions for equilibria. In the fourth example, in a one dimensional setting, we work with in a setting where the logarithm of the reward is a polynomial of order greater than $2$.

\section{Model and control problem}\label{sec:model}
 
We introduce a symmetric preemption game on a diffusion state process, derive the equilibrium relation linking the stopping intensity to the first-mover payoff, and verify that this relation indeed generates a symmetric mixed equilibrium within the class of randomized stopping times based on each player's private randomization.

\subsection{The state process}

Let $D \subset \R^{d}$ be an open connected set, $(\Omega , \mathcal{F},\lbrace \mathcal{F}_t \rbrace_{t \geq 0}, \P)$ be a filtered probability space satisfying the usual conditions supporting an $d-$dimensional brownian motion $W= (W^1,\dots ,W^d)$. Let $\mu: D \rightarrow \mathbb{R}^d $ and a diffusion matrix $\sigma : D \rightarrow \mathbb{R}^{d \times d}$ locally Lipschitz continuous. 
Under $\P_x$, we define the process $X=(X^1,\dots ,X^d)$ the unique strong solution of the SDE
\[
dX^i_t=\int_0^t\mu_i(X_s)dt+\sum_{r=1}^d \int_0^t\sigma_{ir}(X_s)dW^r_s, \ i \in \lbrace 1,\dots, d \rbrace , \  X_0= x \in D\subset \mathbb{R}^d.
\]
As usual we denote by  \(\P_x,\ \E_x\) the law and expectation of the process started from \(X_0=x\)
and we assume $\tau_{D^c}$, (the first exit of $D$) is not finite $\P_x$-almost surely.  Moreover, for every measurable set in $B \subset D, $ we denote $\tau_{B^c}$, the first exit from $B$ and for every $h>0, \ x \in D$, we define  $$\tau_h:= \inf \lbrace t, \  \vert \vert X_t-X_0 \vert \vert  \geq h \rbrace .$$ 
\begin{assumption}\label{ass:diffusion}
For every compact set \(K\subset D\), there exists \(\kappa_K>0\) such that
\[
\xi^\top   a(x)\xi \ge \kappa_K |\xi|^2,
\qquad x\in K,\ \xi\in\R^d,
\]
where from now on $a=((a_{ij})):= \sigma \sigma^T,  $ (as the coefficient are locally lipschitz, this is equivalent to $\sigma \sigma^T$ being definite positive).
\end{assumption}

To characterize the optimal strategies in this manuscript, we work with the infinitesimal generator as an elliptic operator. Nevertheless, due to our probabilistic approach, we will also need to work with the characteristic operator (which will coincide for the equilibrium strategies in which we are interested).
\begin{definition}\label{D:diffusion}

    Let $f: D \rightarrow \mathbb{R}$ be a measurable function. We define the characteristic operator $\mathcal{U}$ as
\[
\mathcal{U}f(x) := \lim_{h\to 0^+}\frac{\mathbb{E}_x f(X_{\tau_{h}}) - f(x)}{\E_x \tau_{h}   }.
\]
The global domain $\text{Dom}(A)$ is the set of measurable functions $f$ for which this limit exists and $\mathcal{U}f$ is continuous on $D$. For any measurable subset $U \subseteq D$, the localized domain $\text{Dom}(\mathcal{U}, U)$ is the set of functions $f$ for which the limit exists and $\mathcal{U}f$ is continuous on $U$. In both cases, $\mathcal{U}$ is called the infinitesimal operator of the process $X$. \\
Similarly, if $B \subset D$ is an open subset and $f: D \rightarrow \mathbb{R}$ is twice continuously differentiable in $B$, we define the infinitesimal generator $\mathcal{L}$ as
$$\mathcal{L}f(x)= \sum_{i=1}^d \mu_i(x) \frac{\partial f}{\partial x_i}(x) +\frac{1}{2} \sum_{i,j=1 }^d a_{ij}(x) \frac{\displaystyle \partial^2 f }{ \displaystyle \partial x_i \partial x_j}(x) , \ \text{for all} \ x \in B  . $$

 \end{definition}

In the one-dimensional setting we take the local time at a point $x_0$ as 
\[
l_t^{x_0} = \mathbb{P}_x\text{-}\lim_{\varepsilon \to 0^+} \frac{1}{2 \varepsilon}\int_0^t  \mathbf{1}_{\{ |X_s - x_0| < \varepsilon \}}\sigma^2(X_s) ds.
\]

\begin{remark}
    Under Assumption~\ref{ass:diffusion}, \(X\) is a strong Markov diffusion. 
In particular, for every \(f\in C_c^\infty(D)\),
\[
f(X_t)-f(X_0)-\int_0^t  \mathcal{U}f(X_s)\,ds
\]
is a local martingale and $ \mathcal{U} f = \mathcal{L}f$ (due to It\^o Formula). 

\end{remark}

To ease the notation, for two adapted $d-$dimensional predictable processes $Z_t,Y_t$ we denote 
$$(Z \cdot Y)_t:= \int_0^t Z_s dY_s=\sum_{i=1}^d \int_0^t Z^i_s dY^i_s . $$ and in the case $Z$ is a one dimensional continuous process, we denote $ \mathcal{E}(Z)$ the stochastic exponential of $Z$ (in particular, we use the results of \cite{KlebFimaLip}). 

\subsection{Setting}
In a multiplayer setting a diffusion \(X\) is observed and $N>1$ players compete to stop first. 
The game is symmetric: every players share the same first-mover payoff
\[
g:D\to(0,\infty).
\] 
We fix a discount rate \(r>0\). 
If player \(i\) stops strictly before everyone at time $t \geq 0$, then player \(i\)'s payoff is
\[
e^{-rt}g(X_{t}),
\]
and player \(j \neq i\)'s payoff is zero. \\
For the rest of the manuscript, we assume the following holds.
\begin{assumption}\label{ass:g}
The function \(g\in C^{2,\alpha}(D)\) for some $\alpha>0$ and is strictly positive (second partial derivates locally Hölder).
\end{assumption}

\begin{definition}\label{D:changeofvariable}
 For each fixed $x \in D$, and a continuous positive real local martingale $M$ such that $\mathcal{E}(M_t)$ is a true martingale, let the  probability measure $\Q_x$ in $\vee_{t \geq 0} \mathcal{F}_{t} $ be defined by 
 $\E_x \left(\frac{d \Q_x}{d\P_x} \vert \mathcal{F}_t \right)=\mathcal{E} \left(M_t  \right)   $ (see \cite[Section 2]{Larsson}). 
 As usual, we denote the expected value operator for this new measure $\Q_x$ as $\E_x^{\Q}$. 

\end{definition}

To find different equlibria from the trivial with value zero, we restrict our attention to randomized Markov strategies represented by state-dependent stopping intensities. We implicitly use that simultaneous stopping does not occur in our setting (see \cite[Lemma 4.5]{christensen2024existence}). 

\begin{definition}
    
Fix \(x\in D\). 
We work in a product space carrying the process \(X\) together with $N$ independent exponential variables \(E_1, \dots ,E_N\sim\Exp(1)\),  independent of $\mathcal{F}_{\infty}$. 
Player \(i\)'s private randomization device is \(E_i\).
 Let $\gamma: \Omega \rightarrow [0,\infty]$ be a stopping time and $\Gamma_t:\Omega \times[0,\infty) \rightarrow [0,\infty)  $ an $\lbrace \mathcal{F}_t\rbrace_t$ adapted right continuous with left limits, increasing function
 We say $\tau^{\gamma, \Gamma}_i$ is a mixed strategy for player $i$ if
 $$\tau^{\gamma , \Gamma}_i=\gamma \wedge \inf \lbrace t : \Gamma_t \geq E_i \rbrace  .$$
When $\gamma \equiv \infty ,$ we denote
\begin{equation}\label{eq:tau-q}
\tau^{\Gamma}_i:=\tau^{\gamma , \Gamma}_i.  
\end{equation}
In general, we denote $\mathcal{R}_0$ the set of $\lbrace \mathcal{F}_t \rbrace_{t \geq 0}$ stopping times and $\mathcal{R}_i$ the set of mixed strategies for player $i$. 
 To ease the notation, if $(\tau_1, \dots ,\tau_N) \in \mathcal{R}_1 \times \dots \times \mathcal{R}_N$,  we denote
$$\tau_{i^-}:= \min_{j \neq i, \  j \in \lbrace 1, \dots ,N  \rbrace}\tau_j. $$

\end{definition}

Although not intrinsic to the control game proposed, we define the following filtrations that will be useful for our proofs.
\begin{definition}
For $i \in \lbrace 1, \dots ,N \rbrace$ we define
$\cG_t^i$ as the completion of the sigma algebra
containing $\mathcal{F}_t$ such that $E_i$ is measurable. 
 Similarly  $\cG_t^{i^-}$ is the completion of the sigma algebra
containing $\mathcal{F}_t$ such that $\wedge_{j \neq i}E_j$ is measurable. 

\end{definition}

\begin{definition}\label{D:strategiesrandomized}
We say that a $\mathcal{F}_t-$adapted,  increasing continuous process $\Gamma_t$ is an \emph{admissible rate} if
\begin{itemize}
\item[i)] The process satisfies the integrability condition
\begin{equation}\label{eq:terminalcondition} 
 \E_x \left(\int_0^{\infty} g(X_s)e^{-rs-N   \Gamma_s} d\Gamma_s   \right)  <\infty, \ \text{for all } x \in D .
\end{equation}

\item[ii)] For every $x \in D$ 
$$ \lim_{t \to \infty} \Gamma_t=\infty, \ \P_x \ a.s .$$

\end{itemize}

If there is a Borel-measurable function $q: D \rightarrow [0,\infty)$, such that $\Gamma_t=\int_0^t q(X_s)ds
 $, we say $q$ is an \emph{admissible density} generating $\Gamma$. 
 We denote the set of admissible densities as $\mathcal{Q}$ and the set of continuous admissible densities as $\mathcal{Q}_c$.

 In the particular case when $\Gamma$ is generated by $q \in \mathcal{Q}$ we denote $\tau^q_i:=\tau^\Gamma_i$.

\end{definition}

\begin{definition}

   We define the payoff function for player $i \in \lbrace 1,\dots, N \rbrace, \  J_i: D \times \mathcal{R}_1 \times \dots \times \mathcal{R}_N \rightarrow \mathbb{R}_+ $  as:
$$J_i(x,\tau_i,\tau_{i^-}):=\E_x e^{-r \tau_i}g(X_{\tau_i}) \mathbf{1}_{\tau_i < \tau_{i^-}}. $$

We say that a $N$-tuple \((\tau_1,\dots, \tau_N )\) is an equilibrium if

\[
J_i(x;\tau_i,\tau_{i^-})\ge J_i(x;\tau,\tau_{i^-})
\qquad\text{for every } \tau \in \mathcal{R}_i .
\]
and in the case that there is an admissible rate $\Gamma_t$ such that  $\tau_i=\tau_i^\Gamma $ for every $i\in \lbrace 1, \dots , N \rbrace,$
we say that $(\tau_1, \dots , \tau_N) $ 
is a symmetric mixed equilibrium. In particular, if  $\tau_i=\tau_i^q$ for some $q \in \mathcal{Q}$ as defined in \eqref{eq:tau-q}, we say that 
$q$ generates a symmetric equilibrium.

\end{definition}

\begin{remark}
    
If all players use the same admissible rate \(\Gamma\), then their stopping times are conditionally independent given \(X\). 
The first stopping time of the game,
\[
\tau^\Gamma:=\tau_1^\Gamma \wedge \dots \wedge \tau_N^\Gamma,
\]
can be written as
$$\inf_t \lbrace t,  \ \Gamma_t > E \rbrace,$$
where $E \sim Exp(N) $ is independent of $\cF^{X}$. 
Therefore it holds (see \cite[Proposition 5]{bodnariu2022local}),
\begin{equation}\label{eq:aggregatekilling}
\P_x(t<\tau\mid \cF_t)
=
 e^{- N\Gamma_t}  .
\end{equation}
We can also use a similar argument, in a more sophisticated case. If we take a $\mathcal{F}_t-$progesive,  increasing continuous process $\Gamma_t$ such that $\Gamma_t \to \infty$ $\P_x$ a.s for all $x\in D$ and for $i  \in \lbrace 1 , \dots ,N \rbrace$ 
$$\tau^{\Gamma}_{i^-}:= \inf \lbrace t, \ \Gamma_t > \min_{j \neq i}E_j \rbrace,  $$
then for $\tau$ a $ \lbrace \cG_t^i \rbrace_{t \geq 0}$ stopping time, we have:
 \begin{equation}\label{eq:aggregatekilling2}
      \P_x (\tau < \tau^{\Gamma}_{ i^{-}}\mid \cG^{i}_{\tau} )=e^{-(N-1)\Gamma_{\tau}}.
       \end{equation}
\end{remark}

\begin{remark}\label{R:valueasintegral}
Equation \eqref{eq:terminalcondition}  just excludes \emph{degenerate} equilibrium values because, using \eqref{eq:aggregatekilling}, if $\Gamma_t$ is $\mathcal{F}_t$ adapted increasing,  continuous process with limit $\infty, \ \P_x-$a.s but does not satisfies   \eqref{eq:aggregatekilling}, we have (see \cite[Prop. 6]{bodnariu2022local})

$$NJ_i(x,\tau_i^{\Gamma},\tau_{i^-}^{\Gamma})=\E_x g(X_{\tau^{\Gamma}})e^{-r \tau^{\Gamma}}=\E_x \int_0^{\infty}g(X_s)e^{-rs-N\Gamma_s} d\Gamma_s=\infty. $$
Moreover, we have that if $V(x) \geq g(x)$ and $\Gamma_t $ is a continuous, increasing and unbounded function such that $V(X_t)e^{-rt-(N-1)\Gamma_t} $ is a local martingale, then:

\begin{multline*}
NV(x) \geq N\E_x V(X_{\tau^\Gamma})e^{-r\tau^\Gamma-(N-1)\Gamma_{\tau}}    =   N\E_x V(X_{\tau_i^\Gamma})e^{-r\tau_i^\Gamma}\mathbf\E_x \left({1}_{\tau_i^\Gamma < \tau_{i^-}}\vert \mathcal{G}^{i^-}_\infty \right)\\=N\E_x V(X_{\tau_i^\Gamma})e^{-r\tau_i^\Gamma}\mathbf{1}_{\tau_i^\Gamma < \tau_{i^-}} 
=  \E_x V(X_{\tau^\Gamma})e^{-r \tau^\Gamma}=\E_x \int_0^{\infty}V(X_s)e^{-rs-N\Gamma_s} d\Gamma_s,
\end{multline*}
with $\tau^\Gamma :=\wedge_{i=1}^N \tau^\Gamma_i.$
\end{remark}
\begin{remark}
Under the hypotheses proposed in this setup, the classical OSP problem 
$$\sup_{\tau \in \mathcal{R}_0} \E_x g(X_{\tau})e^{-r \tau} ,$$
has infinite value because if we denote such a value as $U(x)$ and $\tau^\Gamma$ an equilibrium strategy of our preemptive problem, we have
$$0 <Ng(x) \leq  \E_x g(X_{\tau^\Gamma})e^{-r \tau^\Gamma} \leq U(x). $$
Then $U(x)/N$ is a $r-$excessive function majorant of $g$ . Thus $U(x) \geq U(x)/N >0$ (which is only possible if $U=\infty$). Heuristically, if the value is finite and there a stopping region, then $U=g$ in that region, by waiting \emph{there is not enough to share} for the many players for each one to get $g$. Therefore, excluding the case where it is considered an approximation, the applications of this model are suitable, for example, for the adoption of technologies whose development potential is unknown.
 \end{remark}

\subsection{Main results}\label{subsec:mainresults}

First, we give a characterization, under enough regularity conditions, for existence and uniqueness of symmetric mixed equilibrium defined by general killing rates.

\begin{theorem}\label{T:VerificationRandomizedclock}
Let $\Gamma$ be an admissible killing rate, $V: D \rightarrow (0,\infty)$ a continuous function. Consider the real process $Y= \lbrace Y_t \rbrace_{t \geq 0}$  defined as:
\begin{equation*}
    Y_t:= e^{-rt -(N-1)\Gamma_t}V(X_t),
\end{equation*}
    and the following conditions:

\begin{itemize}
    \item[i)] $V \geq g$.
        \item[ii)] The process $Y$ is a local martingale and satisfies the integrability condition $\E_x Y_{\tau^{\Gamma}} =Y_0=V(x)$.
    \item[iii)] 
    For all $x \in D$ 
     $$\int_0^{\infty} \mathbf{1}_{V(X_s) \neq g(X_s)}d\Gamma_s =0, \ \P_x \ a.s.$$

\end{itemize}
Then,
\begin{enumerate}
    \item If $i),ii),iii)$ holds, then $(\tau_1^{\Gamma}, \dots ,\tau_N^{\Gamma})$ is an equilibrium and its value $J_i(x,\tau^{\Gamma}_i,\tau_{i^-}^{\Gamma})$ is equal to $V(x)$ for all $x \in D, \ i \in \lbrace 1, \dots, N \rbrace$.
    \item Suppose that $(\tau_1^{\Gamma}, \dots , \tau_N^{\Gamma})$ is an equilibrium, $Y$ is the snell envelope of $\lbrace e^{-rt -(N-1)\Gamma_t}g(X_t) \rbrace_{t \geq 0} $, ii) holds. Then $V(x)=J_i(x,\tau^\Gamma_i,\tau^\Gamma_{i^-})$ for all $i \in \lbrace 1 , \dots, N \rbrace$ and i) and iii) hold.  
\end{enumerate}
    
\end{theorem}

With the previous Theorem in mind, in Subsection \ref{SUB:classicaleq}, we work in the case we randomize in all the domain.

\begin{theorem}\label{T:Admissibledensity}
For  the function $q_0(x):= \frac{\displaystyle(\mathcal{L}-r)g(x)}{\displaystyle (N-1)g(x)}, $ assume there is a constant $K>0$ such that 

\begin{align}\label{eq:assuniqueness}
& K\frac{ (\mathcal{L}-r)g(x)}{(N-1)g(x)}\geq \vert \vert  \nabla (\log g)(x) \cdot  \sigma(x) \vert \vert^2  , \quad \text{for all } x \in D. \nonumber \\
& \int_0^{\infty} \frac{(\mathcal{L}-r)g(X_s)}{(N-1)g(X_s)}ds =\infty, \ \P_x \ a.s \ \text{for all } x \in D.
 \end{align}
    Then $q_0(x)\in \mathcal{Q}_c$ and it generates a symmetric equilibrium whose value is $J_i(x,\tau^{q_0}_i,\tau^{q_0}_{i^-})=g(x)$. Moreover,
    \begin{itemize}
        \item[i)] If $q \in \mathcal{Q}$ is locally Hölder, defines a symmetric equilibrium equilibrium with continuous value $V \geq g$ and a point $x_0 \in D$ 
        blongs to the boundary of the set
        $$\lbrace x, V(x)>g(x) \rbrace , $$
        then $ (\mathcal{L}-r)g(x_0)=0$.
          \item[ii)] If $\mathcal{L}g(x)>rg(x)$ for all $x \in D$, then $q_0$ is the only  element of $\mathcal{Q}_c$ that defines a symmetric equilibrium.
    \end{itemize}
\end{theorem}
\begin{remark}
The inequality given in \eqref{eq:assuniqueness} is a sufficient but not always necessary condition and is used only to guarantee we are under the hypotheses of Theorem \ref{T:VerificationRandomizedclock}.  
\end{remark}

In  Section \ref{S:ONEDIMENSIONALMIXED}, the objective is to show that players can get a higher value if they decide not to randomize up to chosen intervals. To show that our candidate $\Gamma$ satisfies the integrability condition ii) of Theorem \ref{T:VerificationRandomizedclock}, our main tool is \cite{KlebFimaLip}.
\begin{assumption}[Assumptions for Section \ref{S:ONEDIMENSIONALMIXED}]\label{A:onesidedonedimensional}
We assume $D \subset \mathbb{R}$ and the coefficients $\sigma$ and $\mu$ are locally Lipschtiz with at most linear growth. Moreover, there is a set of indexes  $I =\lbrace \dots , j,j+1 , \dots  \rbrace \subset \mathbb{Z}  $ and a strictly increasing sequence  $\lbrace x_{n} \rbrace_{n \in I} \subset \bar D$ without accumulation points in $D$ that satisfies (even in the case $D$ is unbounded) 
$$ \inf_{n \in I} x_n=\inf \lbrace x , x \in D \rbrace , \qquad \sup_{n \in I}x_n=\sup \lbrace x, x \in D \rbrace . $$    
\begin{itemize}
\item[i)]
We denote $B:= \bigcup_{  2k+1,2k+2 \in I}  (x_{2k+1},x_{2k+2})$ and assume for each interval $2k+1,2k+2 \in I$:
$$\lim_{t \to \infty}\E_x( \mathbf{1}_{X_s \in (x_{2k+1},x_{2k+2})}g(X_t)e^{-rt})=0, \ \text{ for all } x \in D. $$
   \item[ii)] The function $q_0(x)$ is strictly positive in $B^c$.
\item[iii)] For every $x \in D$, assume $\tau_{B^c}$ is finite $\P_x$ a.s and
$$\E_x \int_0^{\tau_{B^c} }(\mathcal{L}-r)g(X_s) e^{-rs} ds \geq 0 .$$ 
\item[iv)] Let $V^I(x)= \E_x g(X_{\tau_{B^c}} )e^{-r \tau_{B^c}}$. We assume  $\sigma^2 \frac{\displaystyle (V^I)'}{\displaystyle V}$ has at most linear growth (in the separated discontinuity points is defined as zero) and for the measures $\Q_x$ (which is well defined, see \cite{KlebFimaLip}, under our growth conditions for $M_t$) defined by the stochastic exponential of the local martingale $$M_t=\int_0^t\left(\sigma \frac{\displaystyle (V^I)'}{\displaystyle V} \right )(X_s)dW_s,$$ we assume,  
$$  \int_0^{\infty}\frac{(\mathcal{L}-r)g(X_s) \mathbf{1}_{X_s \in B^c} }{(N-1)g(X_s)} =\infty, \ \Q_x \ a.s \  \text{and} \ \P_x \ a.s \text{ for all } x \in D.  $$ 
\end{itemize}

\end{assumption}
\begin{remark}\label{R:onedimensionalextension}
    Assumptions on $\Q$ guarantee no-explosion in finite time once $\mathcal{E}(M)_t$ changes the drift. These conditions are sufficient but not necessary, using the techniques given in \cite{karatzas2015distributiontimeexplosiononedimensional}, in the driftless case , one could study explosive cases when the process under $\mathbb{Q}$ \emph{explodes in the correct direction}.
\end{remark}

\begin{theorem}\label{T:onedimensionalOneinterval} 
Assume $q  \in \mathcal{Q}$, $q\vert_B \equiv 0$ and $q\vert_{B^c} $  is  continuous and is strictly positive when restricted to the intervals of the form $[x_{2k},x_{2k+1}], \ 2k \in I$ and zero outside them. Take a sequence of non-negative numbers $\lbrace C_n \rbrace_{n \in I}$ and the strategies

\begin{multline}\label{eq:badequilibrium}
    \tau^q_{i,I}:= \inf_t \left\lbrace t \geq 0, \ \Gamma_t:= \int_0^t q(X_s)ds+ \sum_{\lbrace x_n \rbrace_{n \in I} \cap D  }  C_n l_t^{x_n}  >E_i  \right\rbrace , \\ i \in \lbrace 1, \dots, N \rbrace .
    \end{multline}
Under hypothesis \ref{A:onesidedonedimensional}, it holds that the times $\tau^q_{i,I}, \ i\in \lbrace 1, \dots N \rbrace$ define a symmetric equilibrium with continuous value $V$ if and only if for all $n \in I$ and $x \in D$:

\begin{equation}\label{eq:kinksC}
C_n= \frac{\displaystyle (V^I)'(x_n^+)-(V^I)'(x_n^-) }{ \displaystyle 2(N-1)g(x_n)}, \quad q(x)=q_0(x)\mathbf{1}_{B^c}(x).
\end{equation}
Moreover, in both cases, it holds
\begin{equation}\label{eq:kinkreached}
V(x)=V^I(x), \ \text{ for all } x\in D.
\end{equation}

\end{theorem}

\begin{remark}
Observe, due to Assumptions \ref{A:onesidedonedimensional}, we have $(V^I-g)(x) \geq 0$, for all $x \in (x_{2k+1},x_{2k+2})$, reaching its minimum at the left and right boundary, which implies $C_n \geq 0$ for all $n \in I $ such that $x_n \in D$.  
\end{remark}

 Finally, in Section \ref{S:MULTIDIMENSIONALMIXED}, in a multidimensional setting, players decide not to randomize inside the connected region defined by a compact manifold $M$ containing the starting point.

\begin{assumption}[Assumptions for Section \ref{S:MULTIDIMENSIONALMIXED}]\label{A:Multidimensionalsetting} 

The set $D \subset \mathbb{R}^d, \ d>1$ and
 \begin{itemize}
     \item[i)] $B\subset D$ is a connected bounded set such that the boundary 
    $M$ is a compact $C^{2,\alpha}, \ \alpha \in (0,1]$, orientable $d-1$ dimensional manifold without boundary and $n: M \rightarrow \mathbb{R}^d$ is the outward normal map (see Definition \ref{D:partition}) .
    \item[ii)] For each point $x \in \bar B $, there is a ball $B_x$ centered in $x$ and a function 
    $\Psi_x=(\Psi^1_x,\dots , \Psi_x^d):B_{x} \rightarrow \mathbb{R}^d ,$ satisfying:
    \begin{itemize}
        \item[a)]   $\Psi_x:B_{x} \rightarrow \Psi_x(B_{x} ) $ is a dipheomorphism such that each $\Psi_x^ i \in C^{2,\alpha}(B_x) $ .
        \item[b)] $\Psi_x(M \cap B_{x})\subset \lbrace y \in \mathbb{R}^d, \ y_d=0 \rbrace . $
         \item[c)] $\Psi_x(B \cap B_{x})\subset \lbrace y \in \mathbb{R}^d, \ y_d>0 \rbrace . $
    \end{itemize}
    
    \item[iii)] We assume $q(x):=q_0(x)\mathbf{1}_{B^c}(x) \in \mathcal{Q}$ , and $q(x)>0$ for all $x\in B^c$. 

    \item[iv)] $V^M(x):= \E_x e^{-r\tau_{B^c}}g(X_{\tau_{B^c}}) $, where $\tau_{B^c}$ is the first exit time of $B$.  There is a constant $K>0$ such that (here $\vert \vert \  \vert \vert, \ \langle \rangle$ are the usual euclidean norm and product respectively):
     \begin{multline*}
              \vert \vert \nabla (\log V^M)(x) \cdot  \sigma(x)   \vert \vert^2+ \langle x,\mu(x) \rangle \\ + \text{trace}(a(x))+\langle x,   \left( \nabla \left(\log V^M(x) \right) \right)\cdot a(x)^T\  \rangle \leq K(1+ \vert \vert x \vert \vert^2 ).
        \end{multline*}
        Here $\nabla (\log V^ M) $ is given an arbitrary value (such as zero) at $M$. 
        Moreover, similar to the previous section,   for the  local martingale $$M_t=\int_0^t\left( \log (\nabla V) \sigma \right )(X_s) \ dW_s,$$  we denote $\mathbb{Q}_x$ the measure defined by $\mathcal{E}(M)$ ( which is well defined, see \cite{KlebFimaLip}, under our growth conditions for $M_t$).

    \item[v)] For all $x \in D$:
    $$ \E_x \int_0^{\tau_{B^c}} (\mathcal{L}-r)g(X_s)e^{-rs}ds  \geq 0. $$ 
    Furthermore, we assume  
$$ \int_0^{\infty}\frac{(\mathcal{L}-r)g(X_s) \mathbf{1}_{X_s \in B^c} }{(N-1)g(X_s)} =\infty, \ \P_x \ a.s \text{ and} \ \Q_x \ a.s, \text{ for all } x \in D.  $$ 
 \end{itemize}
\end{assumption}   
    
Our main tool is \cite{Peskir2007} change of variable formula, which allows us to define locally the local time $\ell^M_t$ at the manifold $M$. An explicit construction is given in Definition \ref{D:localtimeInsurface}. 
\begin{theorem}\label{T:MULTIDIMENSIONALEQUILIBRIUM}
Under Assumption \ref{A:Multidimensionalsetting}, 
    define $C: M \rightarrow \mathbb{R} $ as:  $$ C(x)=  \frac{\langle \nabla g(x)-\nabla (V^M)^{int}(x) , \ n(x)\rangle }{2(N-1)g(x)}  ,$$
   here $(V^M)^{int}$ means a $C^{2,\alpha}(D)$ extension to $D$ of $V^M\vert_B$. Take the stopping times  $ \tau^q_{i,C} ,  \ i \in \lbrace 1,\dots , N \rbrace$ as: 
    $$\tau_{i,C}^q:=\inf \left\lbrace t \geq 0,   \int_0^t q(X_s) \mathbf{1}_{X_s \not \in B}ds + \int_0^t C(X_s) d\ell^M_s >E_i  \right\rbrace .$$
  \begin{enumerate}
\item  
Then,
\begin{itemize}
    \item[i)] $V^M(x)=J_i(x,\tau_{i,C}^q,\tau_{i^-,C}^q
)$ for all $x$ and $i \in \lbrace 1, \dots N\rbrace$.
\item[ii)] 
For all $x \in D$
 $$V^M(x)-g(x)=\E_x \int_0^{\tau_{B^c}} e^{-r s}( \mathcal{L}-r)g(X_{s}) ds,$$
 and in particular $ \lbrace x \in D, \ V(x)> g(x) \rbrace \subset B$.
     \item[iii)] The $N-$tuple $(\tau_{1,C}^q, \dots,\tau_{N,C}^q)$ is a symmetric equilibrium.
\end{itemize}

\item Conversely assume there is a killing rate $\hat{\Gamma}$ such that:
\begin{itemize}
        \item[i)] there is a pair of functions $\hat{q} : D \rightarrow \mathbb{R}_+$, $\hat q \in C(B)\cap C(B^c)$ and $\hat C: M \rightarrow \R_+ $ continuous such that $\hat q \vert_B \equiv 0, \ \hat q(x)>0$ if $x \notin B$ and
        $$\hat{\Gamma}_t=\int_0^t \hat{q}(X_s)ds+ \int_0^t \hat C(X_s)d \ell^M_s.  $$
    \item[ii)] The function $V \in C(D)\cap C^2(B) \cap C^2(D-B) $. 
    \item[iii)] The killing rate $\hat{\Gamma}_t$ defines a symmetric equilibrium with value $V$.
    \end{itemize}
Then
\begin{itemize}
\item[a)] It holds, $\hat{q}(x)=q(x)=q_0(x) \mathbf{1}_{x \notin B}(x)$ and $(\mathcal{L}-r)V(x)=0 $ for all $x\in B$.
        \item[b)] $V(x)=V^M(x)$.
\item[c)] For all $x \in D, \ t>0$, it holds $\P_x$ a.s:
        $$\int_0^{t } \hat C(X_s)d\ell^M_s=\int_0^{t } C(X_s)d\ell^M_s .$$
\item[d)] Consequently, if $d\ell^M$ satisfies the completeness property: 
 $$\text{If }  F\in C(M) , \  \int_0^{t }  F(X_s)d\ell^M_s=0, \ \P_x \ a.s,  \forall x \in D, \ t>0  \Rightarrow F\equiv 0. $$
Then $\hat C =C$
\end{itemize}
\end{enumerate}    

\begin{remark}
    Although, at first glance, Assumption iv) in \ref{A:onesidedonedimensional} and \ref{A:Multidimensionalsetting} for $\Q$ seem elusive, a sufficient condition is for the process $\hat X$ defined by the SDE (with $V=V^I$ or $V^M$, depending on the setting):
$$d\hat{X}_s= \left(\mu(\hat X_s)+  \nabla (\log V(\hat X_s) )  a(\hat X_s)    \right) ds + \sigma (\hat X_s)dW_s, \ \hat{X}_0=x $$
    satisfies the occupation condition
    $$\int_0^{\infty}q_0(\hat X_s)\mathbf{1}_{\hat X _s\in  B^c}ds=\infty , \ \P_x -a.s.,$$
    for all $x \in D$.
\end{remark}

\begin{remark}
    There is a structural difference between the hypotheses \eqref{eq:assuniqueness} for the absolutely continuous case and the hypotheses f the cases with kinks. The main advantage is that in the absolutely continuous case, as long as \eqref{eq:assuniqueness} holds, we can allow $\vert \vert   (\nabla \log g)\sigma\vert \vert   $ to grow more than a linear function.  
\end{remark}

\end{theorem}

\section{Search of an equilibrium defined by an admissible density}\label{S:densitykilling}
It is clear that stopping immediately defines a symmetric equilibrium with zero value.  The purpose of this section is to give a general tool to find and characterize a wider class of symmetric equilibrium, thus the objective is to prove \ref{T:VerificationRandomizedclock} and apply it to find symmetric equilibrium in the class $\mathcal{Q}_c$.

\subsection{A general characterization, Theorem \ref{T:VerificationRandomizedclock} and theoretical tools}

In general, in our proofs, it will be necessary to work with the many filtrations defined. Therefore, we will use that If \(Y\) is  \((\cF_t)\)-martingale, then \(Y\) is also a martingale with respect to \((\cG_t^i)\) (see \cite[Ch. I, Proposition 1.22]{enlargment} ).

\begin{proof}[\textbf{Proof of statement 1, Theorem} \ref{T:VerificationRandomizedclock}]
First, using \eqref{eq:aggregatekilling2} for $\tau \in \mathcal{R}_i$
\begin{align}\label{eq:conditionalexpectation}
J_i(x;\tau,\tau_{i^-}^\Gamma)
&=
\E_x\!\left(e^{-r\tau}g(X_\tau)\ind{\tau<\tau_{i^-}^\Gamma}\right) \nonumber \\
&=
\E_x\!\left(
e^{-r\tau}g(X_\tau)\,
\E_x\!\left(\ind{\tau<\tau_{i^-}^\Gamma}\mid \cG_\tau^{i}\right)
\right) \nonumber \\
&=
\E_x\!\left(
\exp\Bigl(-r\tau- (N-1)\Gamma_\tau \Bigr)g(X_\tau)
\right) \nonumber \\
&\leq
\E_x\!\left(
\exp\Bigl(-r\tau- (N-1)\Gamma_\tau \Bigr)V(X_\tau)
\right) \nonumber \\
&=
\E_x  Y_\tau \leq \E_x Y_0 =V(x), 
\end{align}
because $Y$ is a local non-negative martingale. Second, when $\tau=\tau_i^{\Gamma},$ we use hypothesis iii) and then hypothesis ii) to get the reach the equalities in the previous inequalities,
thus concluding the proof.
\end{proof}

\begin{proof}[\textbf{Proof of statement 2, Theorem} \ref{T:VerificationRandomizedclock}]
Statement i) clearly is satisfied because by hypothesis $Y_0 \geq g(X_0)$.
Now, using \eqref{eq:aggregatekilling2}, we know

$$ 
J_i(x;\tau,\tau_{i^-}^\Gamma)
=
\E_x\!\left(
\exp\Bigl(-r\tau- (N-1)\Gamma_\tau \Bigr)g(X_\tau)
\right).
$$
On the other hand, as $\tau^\Gamma_i$ satisfies (recall $\tau_i^\Gamma$ is a stopping time in $\mathcal{R}_i$)

\begin{multline*}
\sup_{\tau \in \mathcal{R}_i}\E_x \left(\exp\left(-r \tau -(N-1)\Gamma_\tau \right) g(X_\tau) \right) \\ = \E_x \left(\exp\left(-r \tau^\Gamma_i -(N-1)\Gamma_{\tau^\Gamma_i} \right) g(X_{\tau_i^\Gamma}) \right). 
\end{multline*}
Therefore 
$$  0=\E_x \left(\exp\left(-r \tau^\Gamma_i -(N-1)\Gamma_{\tau^\Gamma_i} \right) (g-V)(X_{\tau_i^\Gamma}) \right). 
$$
Now, similarly to the proof of the previous statement,    
 
\begin{align}
0&=N\E_x (g-V)e^{-r \tau_i^{\Gamma}} \mathbf{1}_{\tau_i^\Gamma < \tau_{i^-}^\Gamma}  \nonumber \\ & =\E_x (g-V)(X_{\tau^\Gamma})e^{-r \tau^\Gamma}=N \E_x  \int_0^\infty (g-V)(X_s)e^{-r s -N\Gamma_s} d \Gamma_s  \label{eq:valueasintegral2}.
\end{align}     
Therefore, combining (i) and the previous equality, we deduce (iii) holds.
\end{proof}

We are interested in finding equlibria defined by $\Gamma_t$ such that there are regions where randomization occurs with an admissible continuous rate. Thus the next Lemmas will be useful for all the manuscript. In particular, the following Lemma, although not under the same hypotheses, could be deduced from \cite[eq. (2.3) and (2.4)]{31eac52060c242559cf2c83204a6e7f7}

\begin{lemma}\label{L:secondmomentescapetime}
    For every $R>0, \ x \in D$ it holds:
  $$\lim_{h \to 0^+}\frac{1-\E_x e^{-R \tau_h} }{\E_x \tau_h } =R. $$  
\end{lemma}
\begin{proof}

Fix $x \in D$, $h_0>0$ and denote $B_{h_0}(x)$ the ball centered at $x$ with radius $h_0$ (assume it is contained in $D$). We have:
\begin{align*}
\E_x \tau_{h_0}^2 &=2 \E_x \left(\int_0^{\infty} \mathbf1_{s<\tau_{h_0}} (\tau_{h_0}-s)  d s\right)\\&=  2\E_x \left(\int_0^{\infty} \mathbf1_{s<\tau_{h_0}}\E_{x} (\tau_{h_0}-s \vert \mathcal{F}_s)  d s\right)\\
&= 2\E_x \left(\int_0^{\infty} \mathbf1_{s<\tau_{h_0}}\E_{X_s} (\tau_{h_0}  )  d s\right)\leq 2\sup_{y \in B_{h_0}(x)}\E_y(\tau_{h_0})   \E_x( \tau_{h_0})
\end{align*}
With that estimate in mind, we observe that there exists $\sigma_h \leq \tau_h $ such that
  $$\lim_{h \to 0^+}\frac{1-\E_x e^{-R \tau_h} }{\E_x \tau_h } =R-R^2\lim_{h \to 0^+}\frac{\E_x \sigma^2_h }{\E_x \tau_h }=R  . $$  

\end{proof}

\begin{lemma}\label{L:Charactersticoperatorinrandomizationzone}
    Assume  $\Gamma_t$ is an admissible rate such that there is a  function $q: D \rightarrow \R_+$ with support in an open set $B$ such that $q\vert_B$ is continuous and a continuous process $\hat \Gamma_t $ such that:
    \begin{align*}
        &\Gamma_t= \int_0^t q(X_s)ds+ \hat \Gamma_t, \quad \int_0^{\infty} \mathbf{1}_{X_s \in B}  d{\hat \Gamma_t }=0,  \\
        & \text{ if } d(x,B^c)>h, \ \text{then } \hat \Gamma_{t+\tau_h} = \theta_{\tau_h}
        \hat \Gamma_{t},   \quad \P_x \ a.s, \ \text{ where } \theta \text{ is the  shift operator.}\\
        & \text{In other words, }  \hat \Gamma_{t+\tau_h}(\omega) = \hat \Gamma_{t}  (\theta_{\tau_h}\omega), \text{ is taken as the shift of the trajectory.}
         \\
        &   V^q(x):= J_1(x,\tau^q_1,\tau^q_{1^-}) \text{ is continuous in } x. 
    \end{align*}
    Then, for every $x \in B,$ 
 $V^q(x)\in dom(B)$ 
 and in particular
 $$ \mathcal{U} V^q(x)= -q(x)g(x)+V^q(x)(r+Nq(x)), \ \text{for all } x \in B.$$
\end{lemma}
\begin{proof}
 Set $\tau^q:= \tau_1^q \wedge \dots \wedge \tau_N^q  $. As in Remark \ref{R:valueasintegral} we rewrite $NV^q$:
\begin{align}\label{eq:markovproperty}
   N V(x)=&\E_xg(X_{\tau^q_I})e^{-r\tau_I ^q}=\E_x \int_0^{\infty}Ne^{-rs-N\Gamma_s}g(X_s)d \Gamma_s \nonumber\\ =&N\E_x\left( \int_0^{\infty}e^{-rs-N\Gamma_s } q(X_s)g(X_s)ds+ \int_{\tau_h}^{\infty}e^{-rs-N \Gamma_s}g(X_s) d\hat\Gamma_s\right) \nonumber \\
    =& N\E_x\left(\int_0^{\tau_h}e^{-rs- N\Gamma_s}q(X_s)g(X_s)ds  + \int_{\tau_h}^{\infty}e^{-rs-N\Gamma_s } g(X_s)d\Gamma_s \right) \nonumber\\ 
    =& N\E_x\left(\int_0^{\tau_h}e^{-rs- N\int_0^s q(X_u)du}q(X_s)g(X_s)ds  +e^{-r \tau_h-N\int_0^{\tau_h} q(X_u)du} V(X_{\tau_h}) \right)
    \end{align}

Therefore
\begin{multline}\label{eq:forcharacteristicoperator1}
\E_x NV^q(X_{\tau_h})-NV^q(x) \\=    \E_x\left(\int_0^{\tau_h}  -Nq(X_s)g(X_s) \exp \left(-rs -\int_0^s Nq(X_u)du \right)ds \right. \\ \left.+NV^q(X_{\tau_h}) \left(1- \exp \left( -r\tau_h- \int_0^{\tau_h} Nq(X_u)du \right) \right)\right).   
\end{multline}
On the other hand, fix $h_0>0$ and denote $q_{m_0},q_{M_0}$ the minimum and maximum respectively of $q(x)$ when $  \ \vert \vert x-x_0\vert \vert \leq h_0$,  we have (recall $\tau_h \leq h)$:
\begin{multline}\label{eq:inequalityforcharacteristic} r+Nq_{m_0}= \lim_{h \to 0^+}\frac{\displaystyle \E_x \left(1-e^{-(r+Nq_{m_0})\tau_h} \right) }{\displaystyle \E_x \tau_h} \\\leq \liminf_{h \to 0^+}\frac{\displaystyle \E_x \left(1-\exp\left( -r \tau_h -\int_0^{\tau_h}Nq(X_s)ds\right) \right) }{\displaystyle \E_x \tau_h}  \\
\leq \limsup_{h \to 0^+}  \frac{\displaystyle \E_x \left(1-\exp\left( -r \tau_h -\int_0^{\tau_h}Nq(X_s)ds\right) \right) }{\displaystyle \E_x \tau_h} \\   \leq   \lim_{h \to 0^+}\frac{\displaystyle \E_x \left(1-e^{-(r+Nq_{M_0})\tau_h} \right) }{\displaystyle \E_x \tau_h}=r+Nq_{M_0} 
\end{multline}
Thus, as $h_0$ is arbitrary small, we can make $q_{M_0}$ and $q_{m_0}$ arbitrary close to $q(x)$, so by \eqref{eq:forcharacteristicoperator1} we deduce
\begin{equation}\label{eq:Ageneralcase}
    \lim_{h \to 0^+}\frac{E_x NV^q(X_{\tau_h})-NV^q(x) }{\E_x \tau_h}=-Nq(x)g(x)+NV^q(x)(r+Nq(x)),
    \end{equation}

concluding the proof

\end{proof}

\subsection{Equilibrium defined by an admissible continuous density }\label{SUB:classicaleq}
Fix an intensity \(q \in \mathcal{Q}_c \), and all the players use the strategy generated by it. We assume The terminal condition \eqref{eq:terminalcondition} holds for every $t \geq 0 , \ x \in D $. The main idea is to use condition \eqref{eq:assuniqueness} and Theorem \ref{T:VerificationRandomizedclock} to characterize the equilibrium strategies defined by admissible densities.

\begin{proposition}\label{P:verificationQdensity}
Let $q \in \mathcal{Q}_c $, such that $V(x):=J_i(x,\tau_i^q,\tau_{i^-}^q)$ is continuous then
\begin{itemize}
\item[i)]
If the admissible density $q \in \mathcal{Q}$ generates a symmetric mixed equilibrium then  $V$  satisfies
\begin{equation}\label{HJB}
    \mathcal{U} V- (r+q(N-1))V \equiv 0, \ V\geq g , \ Vq=gq.
\end{equation}
\item[ii)] Conversely, if we assume that $q$ is also locally Hölder , the value $V$ is continuous and satisfies \eqref{HJB}, then $q$ generates a symmetric mixed equilibrium.

\end{itemize}

\end{proposition}

 \begin{proof}[\textbf{Proof of statement i)}]
  
  First of all $\tau \equiv 0$ is a stopping time , thus $V(x) \geq g(x)$. Second, due to Lemma \ref{L:Charactersticoperatorinrandomizationzone} we have:
\begin{equation}\label{eq:submartingale}
        0=  \mathcal{U} V (x)+q(x)g(x)-V(x)(r+Nq(x)) \leq   \mathcal{U}V(x)-V(x)(r+(N-1)q(x)).   
\end{equation}
For the other inequality, consider the shifted time 
$$\tau^q_{i, \theta_h}:= \inf \left\lbrace t \geq \tau_h: \int_{\tau_h}^{t} q(X_s)ds > E_i \right\rbrace  .$$
On the one hand,
\begin{multline}\label{eq:shiftingdensity}
   J_i(x,\tau^q_{i, \theta_h},\tau_{i^-}^q )=\E_x g(X_{\tau^q_{i, \theta_h}})\exp\left(-r \tau^q_{i, \theta_h}-\int_0^{\tau^q_{i, \theta_h}}(N-1)q(X_s)ds \right) \\= \E_x \exp \left(-r\tau_h -\int_0^{\tau_h}(N-1)q(X_s)ds \right) \left(J(X_{\tau_h},\tau_i^q,\tau_{i^-}^q) \right)  
\end{multline}
On the other hand, by hypothesis, we have $ J_i(x,\tau^q_{i, \theta_h} ,\tau_{i^-}^q) \leq V(x)$. We apply this inequality in \eqref{eq:shiftingdensity} to get:
$$0 \geq  \frac{  \E_x \exp \left(-r\tau_h -\int_0^{\tau_h}(N-1)q(X_s)ds \right) V(X_{\tau_h})-V(x)}{\E_x \tau_h} . $$
By taking $h \to 0^+$, adding and substracting $V(X_{\tau_h})$ , we get
$$0 \geq  \mathcal{U}V(x)-(r+(N-1)q(x))V(x) $$
 Therefore  $\mathcal{U} V+qg-(r+Nq)V= \mathcal{U}V - (r+(N-1)q )V \equiv 0$, thus concluding the proof.
 \end{proof}
 
 \begin{proof}[\textbf{Proof of statement ii)}]

 We have  $\mathcal{U} V-qg-(r+Nq)V= \mathcal{U}V - (r+q )V \equiv 0$. Using \cite[Theorem 5.9, p. 158]{dynkin1965markov}, we deduce  $V\in C^2(D)$ and $\mathcal{U}V= \mathcal{L}V$ . 
Now Define
\begin{equation}\label{eq:usefullocalmartingale}
    M_t^{V,r}
:=
\exp\Bigl(-rt-\int_0^t (N-1)q(X_s)\,ds\Bigr)V(X_t),
\qquad t\ge0,
\end{equation}
    By Dynkin formula, 
\[
dV(X_t)=\mathcal{L}V(X_t)\,dt+dN_t
\]
for a local martingale \(N_t\). 

Hence
\[
dM_t^{V,r}
=
\exp\Bigl(-rt-\int_0^t (N-1)q(X_s)\,ds\Bigr)
\Bigl((\mathcal{L}V-(r+(N-1)q)V)(X_t)\,dt+dN_t\Bigr).
\]
By hypothesis, the drift term vanishes, so \(M^{V,r}\) is a local martingale, thus we can apply directly statement 1 of Theorem \ref{T:VerificationRandomizedclock} and conclude the proof.

\end{proof}

\begin{lemma}\label{L:wittylemma}
    The function $q_0$ as defined in Theorem \ref{T:Admissibledensity}  belongs to the set $   \mathcal{Q}_c$, defines an equilibrium and
    $$ J_i(x,\tau^{q_0}_i,\tau^{q_0}_{-i})=g(x), \ \text{for all } x\in D, \ i \in \lbrace 1, \dots , N \rbrace.$$
\end{lemma}
\begin{proof}
    Take $M_t^{g,r}$ with $q=q_0$ as in \eqref{eq:usefullocalmartingale}, which is a non-negative local martingale by construction, thus as in the proof of \ref{T:VerificationRandomizedclock}:
   \begin{multline}\label{eq:reachg}
      Ng(x) \geq N  J_i(x,\tau_i^{q_0},\tau_{i^-}^{q_0}) =\E_x \left(g(X_{\tau_1^{q_0} \wedge \dots \wedge \tau_N^{q_0}  } )e^{-r (\tau_1^{q_0} \wedge \dots \wedge \tau_N^{q_0})} \right) \\=\E_x \left(\int_0^{\infty} g(X_u)q_0(X_u) \exp \left(-ru -N\int_0^u q_0(X_s)ds \right)du \right). 
       \end{multline}
   Therefore the expression is finite (so $q_0 \in Q)$. \\
  %
For
$\Gamma_t:= \int_0^t q_0(X_s)ds  ,$
we know  $Y_t=g(X_t)e^{-rt-(N-1)\Gamma_t } $  
is positive local martingale. Thus what remains to do, according to Theorem \ref{T:VerificationRandomizedclock} is to check statement ii) of that theorem. We have:

$$Y_t=g(x)\exp\left(  \left( \frac{1}{Y} \cdot Y\right)_t -\frac{1}{2} \left\langle \frac{1}{Y} \cdot Y\right\rangle_t     \right) .$$
  Take:  $$ {}_s\tau^q= \inf_t \left\lbrace t,   \int_0^t q_0(X_u)du \geq s \right\rbrace,$$   
and observe $$
\E_x Y_{\tau^q}= \int_0^\infty \E_x Y_{{}_s\tau^q} e^{-s}ds.$$
Therefore, it is enough to prove, due to Novikov criterion,
$$\E_x \left( \exp \left(\frac{1}{2} \left\langle \frac{1}{Y} \cdot Y \right\rangle_{{}_s\tau^q} \right) \right)< \infty $$
This term can be rewritten as
\begin{multline*}
 \left( \frac{1}{g^2(X)} \cdot \langle g(X) \rangle \right)_{\tau_s^q} =\int_0^{\tau_s^q} \vert \vert  (\nabla(\log g)(X_u) ) \sigma (X_u)  \vert \vert^2 du \\ \leq \int_0^{\tau_s^q} q_0(X_u) Kdu=Ks<\infty. 
\end{multline*}

\end{proof}

\begin{proof}[Proof of Theorem \ref{T:Admissibledensity}]
    First, notice that the first statement is a direct consequence of Proposition
\ref{P:verificationQdensity} and  Lemma \ref{L:wittylemma}.  \\
Second, due to the fact $q$ is $\alpha-$Hölder and Proposition \ref{P:verificationQdensity}, we have $V\in C^2$ and $$(\mathcal{L}-r-(N-1)q)V=0, \ Vq=gq.$$ Thus $\Gamma$ increases only when $V=g$. Take now $x_0 $ in the boundary of the set $\lbrace x , V(x)>g(x) \rbrace$. We have
    \begin{equation}\label{eq:uniquenessdifference0}
                 (\mathcal{L}-r)V(x_0)=0, \ 
          (\mathcal{L}-r)g(x_0)=(N-1)q_0(x_0)g(x_0).
    \end{equation}
    On the other hand, the function $W(x):=V(x)-g(x)$ is non negative and $W(x_0)=0,$ thus $\mathcal{L} W(x_0)=\mathcal{U}W(x_0) \geq 0$. Therefore \begin{equation}\label{eq:uniquenessdifference}
  0 \leq  (\mathcal{L}-r)W (x_0)=\mathcal{L}(V-g)(x_0) =-  (N-1)q_0(x_0)g(x_0) \leq 0.
    \end{equation}
So, by \eqref{eq:uniquenessdifference0} , we have
\begin{equation*}
    q_0(x_0)g(x_0)=0,
    \end{equation*}
Thus concluding the proof.

\end{proof}

\section{Symmetric equilibrium via non-absolutely continuous killing}\label{S:ONEDIMENSIONALMIXED}

In Section \ref{S:densitykilling} we gave sufficient conditions so that it is not possible to reach an equilibrium with value bigger than $g$. In this section, we work in a one-dimensional setting and add an extra source of randomization in the form of a local time that allows to randomize in an open set whose boundary is a set of isolated points. Heuristically, the principle of indifference of the form $(\mathcal{L}-r)g=(N-1)qg$ is the same, but now we have different \emph{clocks} in the form of kinks at the points where the local time appears. Before working with the main Theorem of this Section \ref{T:onedimensionalOneinterval}, we need to show that the proposed strategy reaches the function $V^I$. For the rest of the Section, we assume Assumptions \ref{A:onesidedonedimensional} hold.

\begin{proposition}\label{P:onedimensionalreachability}
    For the strategies $\tau_{i,I}^q$, the constants $C_n$ and $q$ as defined in \eqref{eq:kinksC}, the following holds for all $x \in D$:
$$J_i(x,\tau_{i,I}^q,\tau_{i^-,I}^q)=N^{-1} \E_x V^I(X_{\tau_{I}^q} )e^{-r\tau_{I}^q}=V^I(x) .$$

\begin{proof}
    The first equality is clear, because $V^I(x)=g(x)$ if $x \notin B$ and 
  $$J_i(x,\tau_{,I}^q,\tau_{i^-,I}^q)=N^{-1} \E_x g(X_{\tau_{I}^q} )e^{-r\tau_{I}^q}.$$  To prove the second equality, for an arbitrary $u >0,$ define the stopping time in $\mathcal{R}_0$:
  \begin{equation}\label{eq:stoppingtimeatfixedE}
   {}_u\tau_I^q= \inf \lbrace t, \ \Gamma_t \geq u \rbrace,  
  \end{equation}
  which is finite due to Assumption \ref{A:onesidedonedimensional}.
Thus it is clear $\Gamma_{_u\tau_I^q}=u $.  Thus, observe:
\begin{align*}
   N J_i(x,\tau_{,I}^q,\tau_{i^-,I}^q)&= \E_x V^I(X_{\tau_{I}^q} )e^{-r\tau_{I}^q}\\ &=  \int_0^{\infty} \E_x \left( V^I(X_{{}_u\tau_{I}^q} )e^{-r\ {}_u\tau_{I}^q-(N-1)\Gamma_{_u\tau_I^q}} \right)  Ne^{- u}du.
\end{align*}
 Therefore, it is enough to prove that for every $u>0$ 
 \begin{equation}\label{eq:reacheabilityfixedEonedimension}
     \E_x \left( V^I(X_{{}_u\tau_{I}^q} )e^{-r\ {}_u\tau_{I}^q -(N-1)\Gamma_{_u\tau_I^q}} \right)=V^I(x).
 \end{equation}
For that endeavor, using the equality (when it makes sense) $\mathcal{L}\log V^I=  \frac{\mathcal{L}V^I}{V^I}- \frac{((\sigma \log V^I) ')^2}{2} $ and the fact $\mathcal{L}V^I(x)=rV^I(x)$ when $x \in B$ , we get

\begin{align}\label{eq:martingaledecompostion}
    V^I (X_t)&e^{-rt -(N-1)\Gamma_t } \nonumber \\ =V^I(x)&\exp \left( \int_0^t \mathcal{L}(\log (V^I))(X_s)ds +\int_0^t \sigma(X_s)\left( (\log V^I)' \right) (X_s)dW_s\right. \nonumber \\ & \left.+ \sum_{m \in I}l_{x_m}^t  \frac{((V^I)^+)'(x_m)-((V^I)^-)'(x_m) }{2V^I(x_m)}- rt -(N-1)\Gamma_t      \right) \nonumber
   \\= V^I(x)& \exp \left( \int_0^t \sigma(X_s)\left( (\log V^I)' \right) (X_s)dW_s-\frac{1}{2}\int_0^t \sigma^2(X_s) \left((\log(V^I))'(X_s)\right)^2 ds \right). 
\end{align}
So, by taking the non-negative local martingale $$M_t:=\mathcal{E}\left(\displaystyle\int_0^{\cdot} \sigma(X_s)\left( (\log V^I)' \right) (X_s)dW_s\right)_t ,$$  we deduce that \eqref{eq:reacheabilityfixedEonedimension} is equivalent to prove:
$$\E_x \mathcal{E}(M)_{\tau}=1,  $$
which is true because it is a martingale (see \cite{KlebFimaLip}) and:
\begin{equation}\label{eq:reachabilityofExponentialonedimensional}
  1\geq \E_x \mathcal{E}(M)_{\tau}\geq \lim_{N \to \infty} \E_x \mathcal{E}(M)_{\tau} \mathbf{1}_{\tau <N}= \lim_{N \to \infty} \Q_x (\tau <N)  =1. 
\end{equation}

\end{proof}

\end{proposition}

\begin{proof}[\textbf{Converse of Theorem \ref{T:onedimensionalOneinterval}}]
We have $V^I$ which satisfies $i)$ and $iii)$  of  Theorem \ref{T:VerificationRandomizedclock}. Moreover $\Gamma_t$ is unbounded because $q \textbf{1}_{B} $ is. So it remains to show $Y$ is a local martingale and $\E_x Y_\tau=Y_0$, which was proven in the previous Proposition \eqref{P:onedimensionalreachability}.

\end{proof}

To prove the direct implication of Theorem \ref{T:onedimensionalOneinterval}, we first need some previous results.

For the rest of this section, Assumption 
\ref{A:onesidedonedimensional} also holds and $(\tau^q_{1,I},\dots ,\tau^q_{I,N})$ defined in Theorem \ref{T:onedimensionalOneinterval}, are symmetric equilibrium with continuos value $V$ (that later will be proven to be equal to $V^I$).

\begin{lemma}\label{L:DomainInfinitesimalKINK}
    The function  $V \in C^2(D- (\lbrace x_n \rbrace_{n \in I} )$
\begin{equation}\label{eq:kinkedequalitygenerator}
    (\mathcal{L}-r)V(x)=(N-1)qV(x) \ \text{ for all } x\in D - (\ \lbrace x_n \rbrace_{n \in I}  )  
    \end{equation}
    and $V(x)q(x)=g(x)q(x)$ .
\end{lemma}

\begin{proof}
Using $V\geq g$ and Lemma \ref{L:Charactersticoperatorinrandomizationzone}, we have
\begin{equation}\label{eq:kinkedequalitygenerator2}
\mathcal{U}V(x)=-q(x)g(x)+V(x)(r+Nq(x))\geq V(x)(r+(N-1)q(x)),
\end{equation}
where the last inequality comes from $V \geq g$.  The other inequality can be deduced with the same argument as \eqref{eq:shiftingdensity} thus  \eqref{eq:kinkedequalitygenerator} holds with $\mathcal{U}$ which implies $V^I$ is twice continuously differentiable in $C^2(D- \lbrace x_n \rbrace_{n \in I})$ and we can replace $\mathcal{U}$ with $\mathcal{L}$. Finally, from \eqref{eq:kinkedequalitygenerator2}, we deduce $V(x)q(x)=g(x)q(x)$ and conclude the proof.

\end{proof}

From \eqref{eq:kinkedequalitygenerator2} and the fact $V \geq g$, we can deduce the following equalities
\begin{corollary}\label{C:randomizationinintervals}
  For all $x \in [x_{2k},x_{2k+1}] $ 
  $$V(x) =g(x) , \ q(x)=q_0(x).$$
  
\end{corollary}

The equality $(\mathcal{L}-r-(N-1)q)V^I=0$ in $D- ( \lbrace x_n \rbrace_{n \in I} )$ gives us a local characterization of $V$

\begin{proposition}\label{P:randomizationintervalslocalrepresentation}
For a fixed $2k+1, 2k+2 \in I$, the function $V \vert_{[x_{2k+1},x_{2k+2}]}$ satisfies
\begin{align}\label{eq:intervaldirichlet}
    \left\{
\begin{array}{ll}
(\mathcal{L}-r)V(x)=0, & \text{if } x \in (x_{2k+1},x_{2k+2}), \\
V(x)=g(x), & \text{if } x \in \lbrace x_{2k+1},x_{2k+2} \rbrace. 
\end{array}
\right.
\end{align}
and \eqref{eq:kinkreached} holds.
Here, when one of the endpoints is $-\infty$ or $+\infty$ , the equations are understood as one-sided.
\end{proposition}
\begin{proof}
This Proposition is deduced from the fact $q=0$ in the intervals of the form $(x_{2k+1},x_{2k+2})$, applying Corollary \ref{C:randomizationinintervals} and Lemma \ref{L:DomainInfinitesimalKINK} (we use the hypothesis that the value function is continuous).
\end{proof}

\begin{remark}
The one-sided case of the previous Proposition is well defined because we assume $q \in \mathcal{Q}$, which implies, in the case $q=0$ in a half-line of the form $(-\infty,x_0]$ that the process reaches $x_0$ in finite time $\P_x$ almost surely for $x \leq x_0$.
\end{remark}

\begin{proof}[\textbf{Proof of direct implication, Theorem \ref{T:onedimensionalOneinterval}}]

Observe, due to Corollary
\ref{C:randomizationinintervals} and Proposition
\ref{P:randomizationintervalslocalrepresentation}, $V=V^I$ and the only statement that is left to prove is that \eqref{eq:kinksC}  holds. \\ 
On the one hand, like in \eqref{eq:conditionalexpectation} for $\tau \in \mathcal{R}_i$
\begin{align}\label{eq:conditionalexpectation}
J_i(x;\tau,\tau_{i^-}^\Gamma)
&=
\E_x\!\left(
\exp\Bigl(-r\tau- (N-1)\Gamma_\tau \Bigr)g(X_\tau)
\right) \nonumber \\
&=
\E_x\!\left(
\exp\Bigl(-r\tau- (N-1)\Gamma_\tau \Bigr)V(X_\tau)
\right) \nonumber =
\E_x(Y_\tau) \leq \E_x Y_0 =V(x). 
\end{align}
Thus $Y_t:=V(X_{t })e^{-r t-(N-1) \Gamma_T} $ is a non-negative supermartingale. On the other hand $\E_x Y_{\tau_{i,I}^{q}} =Y_0 ,$ so we deduce it is a true martingale up to $\tau_{i,I}^{q}$. We now proceed as \eqref{eq:martingaledecompostion} to rewrite $Y_{t \wedge \tau_{i,I}^{q} }$ as:

\begin{equation}\label{eq:martingalestochasticspecial}
   \mathcal{E}\left(M\right)_{t \wedge \tau_{i,I}^{q}}  \exp \left( \sum_{\lbrace x_n \rbrace_{n \in I} \cap D  }\left( \frac{((V^I)^+)'(x_m)-((V^I)^-)'(x_m) }{2V^I(x_m)} - C_n \right)  l_{t \wedge \tau_{i,I}^{q} }^{x_n}   \right).
\end{equation}
Taking stochastic logarithm on both sides, we conclude that 
$$   \left( \sum_{\lbrace x_n \rbrace_{n \in I} \cap D  }\left( \frac{((V^I)^+)'(x_m)-((V^I)^-)'(x_m) }{2V^I(x_m)} - C_n \right)  l_{t \wedge \tau_{i,I}^{q} }^{x_n}   \right)$$
is a continuous local martingale with finite variation, thus it must be identically zero which implies that the coefficients multiplying the local times need to be zero.

\end{proof}

\section{Multi-dimensional case}\label{S:MULTIDIMENSIONALMIXED}
In this section, we assume Assumption \ref{A:Multidimensionalsetting} holds. The purpose is to construct an equilibrium strategy when players do not randomize in an open, bounded  set. 
\begin{remark}
    The previous subsection is not a particular case of this one because in that case $M$ the non-randomization sets were a non-connected union of non-necessarily bounded open sets.
\end{remark}

\subsection{Theoretical tools}
For the rest of the section, we are under Assumption \ref{A:Multidimensionalsetting} and use the same notation.
\begin{definition}\label{D:partition}
    We need some previous definitions:

    \begin{itemize}
    \item[i)] As $\bar B$ is compact, we can take a finite atlas of the form  $\lbrace (B_i,\Psi_i=(\Psi_i^1, \dots ,\Psi_i^d)), i =1,\dots ,m \rbrace ,$ where each $B_i$ is a ball of the form $B_x$ as defined in Assumption \ref{A:Multidimensionalsetting} .
      \item[ii)] For each $x \in M\cap B_i$, we define the outward normal as $$n(x):= \frac{- \nabla \Psi_i^d(x)}{\vert \vert \nabla \Psi_i^d (x) \vert \vert } .$$
      Notice we can extend $n(x)$ domaind to all $\mathbb{R}^d$ because $\vert \vert \nabla \Psi_i^d (x) \vert \vert \neq 0$ for all $x \in B_i $ (by shrinking $B_i$ if necessary).

\item[iii)] Observe that for each $i \in \lbrace 1,\dots , m \rbrace,$ there is $j^ i \in \lbrace 1 , \dots , d \rbrace$ such that $$\frac{\partial \Psi_i^d}{\partial x_{j^i}} (x)\neq 0,\ \text{ for all } x \in B_i. $$
Thus, for each $i$ there is a function $b_i:B_i \rightarrow \mathbb{R}$ such that
\begin{align*}
    & x \in B_i \cap M \Leftrightarrow x \in B_i, \ x_{j^i}= b_i(x_1,\dots ,x_{j^i-1},x_{j^i+1},\dots ,x_d) =:b_i(x_{j^i-} ), \\
    & \nabla b_i(x)\\ &=-\left(\frac{\Psi_i^d (x_1,\dots , x_{j^i-1},b_i(x_{j^i-}),x_{j^i+1}, \dots ,x_d)}{\partial x_{j^ i}} \right)^{-1}  \nabla_{x_{j^i-}}\Psi_i^d(x_{j^ i-},b(x_{j^i-})).
\end{align*}
Where from now on $\nabla_{x_{j^i-}}\Psi_i^d(x_{j^ i-},b(x_{j^i-})):$ is the gradient of  $\Psi_i^d$ evaluated at  $$ (x_1,\dots , x_{j^i-1},b_i(x_{j^i-}),x_{j^i+1}, \dots ,x_d)$$   minus the coordinate $j^ i$. With that notation we get:
\begin{multline*}
    n(x)=sign\left(\frac{\Psi_i^d (x_1,\dots , x_{j^i-1},b_i(x_{j^i-}),x_{j^i+1}, \dots ,x_d)}{\partial x_{j^ i}} \right)\\
   \times \left(\frac{\partial b_i}{\partial x_1},\dots ,\frac{\partial b_i}{\partial x_{j^i-1}},-1 , \frac{ \partial b_i}{\partial x_{j^i+1}}, \dots ,\frac{\partial b_i}{\partial x_{d}} \right)\left(\sqrt{1+ \sum_{r \neq j^i}\left(\frac{\partial b_i(x_{-j^i})}{\partial x_r}\right)^2 } \right)^{-1}.
 \end{multline*}   

    \item[v)] If a function $G \in C^0(\mathbb{R}^d) \cap C^2(\overline{B}) \cap C^2(B^c)   $, we denote $G^{ext}, \ G^{int}$ a couple of twice continuosly differentibale functions such that  $G^{ext}:=G\vert_{ B^c}, \ G^{int}:=G\vert_{\overline{B}}$ (which might not be unique).
    \item[vi)]Let $\pi_0, \ \pi_1, \dots, \ \pi_m \in C^\infty (\mathbb{R}^d)$ be a unity partition of $B_0, \ B_1, \dots ,\ B_m$ respectively, where $B_0$ is an open, connected set with $C^\infty$ boundary such that $B_0^c \subset \bigcup_{i=1}^m B_i, \ B_0 \cap M = \emptyset$. 
    \end{itemize}

\end{definition}

For precise references , see \cite[Ch. III]{GuillemanPollack}  respectively.

\begin{remark}
    The function  $V^M$, as in Assumptions \ref{A:Multidimensionalsetting},  is continuous and $V^M \in C^2( \bar B) \cap C^2( B^c)$, see \cite[VI, Thrm. 6.14]{GILBRADTRUDINGER}. Here, as in \cite{Peskir2007}, for an open subset $U$, $f \in C^2( \bar U) $ , means that $f $ is twice continuously differentiable in $U$ and $U$ has a $C^2$ extension. It is worth mentioning that in the reference given \cite{GILBRADTRUDINGER}, the definition   $C^2( \bar U) $ is that the second derivates have a continuous extension in the closure of $U $ (which implies our definition due to $\overline{B}$ being compact and $C^{2,\alpha}$, see \cite[VI, Lemma 6.38]{GILBRADTRUDINGER}) .
\end{remark}

Like in \cite{Peskir2007}, for $b_i$ defined in i) of Definition \ref{D:partition} we take the local time of $X$ in the graph $b_i$ as the limit in $\P_x$ probability:
$$\ell_s^{b_i}:=  \lim_{\epsilon \to 0}\frac{1}{2 \epsilon} \int_0^s \mathbf{1}_{  \vert X^{j^i}_r- b_i(X^{-j^i}_r)  \vert < \epsilon } d\langle  X^{j^i}_r- b_i(X^{-j^i}_r), X^{j^i}_r- b_i(X^{-j^i}_r) \rangle_r  .$$
 We cannot apply the change of variable given in  \cite{Peskir2007} because the set $M$ is only locally a graph. Thus, we proceed to define the local time in $M$ (which a priori could be dependent on $b_i$).
\begin{definition}\label{D:localtimeInsurface}
   Take $\pi_i, \ b_i$ as in Definition \ref{D:partition} (recall $\pi_i$ has support on $M_i$), we define
   $$
 d\ell^M_s:= \sum_{i=1}^m  \pi_i(X_s)\mathbf{1}_{(X_s^{j^i}=b_i(X_s^{j^i-}))} \left(\sqrt{1+ \sum_{r \neq j^i}\left(\frac{\partial b_i(X^{-j^i}_s)}{\partial x_r}\right)^2 } \right)^{-1}d\ell^{b_i}_s(X) 
$$ 
\end{definition}
\begin{remark}
  The measure  $d\ell^M_s$ has no atoms.
\end{remark}

The main objective of this subsection is to construct an equilibrium when the players randomize outside $B$.

\begin{proposition}\label{P:CHANGEOFVARIABLE!}
    Let $F: \R^d \rightarrow \mathbb{R} $ be a continuous function, twice continuously differentiable in the closure of the connected components defined by $M$ such that $F(X_1,\dots, X_d)$ is  a semimartingale, then:
 \begin{align*}
F(X_t) &= F(X_0)  +  \sum_{r=1}^d \int_0^t \mathbf{1}_{X_s \notin M}   \frac{\partial F}{\partial x_r}(X^1_s, \dots,  X^d_s) \nonumber  dX^r_s \\
&+ \frac{1}{2} \sum_{r,k=1}^d \int_0^t \mathbf{1}_{X_s \notin M}   \frac{\partial^2 F}{\partial x_r \partial x_k}(X^1_s, \dots,  X^d_s) \, d\langle X^r, X^k \rangle_s  \\ & + \frac{1}{2} \int_0^t \langle \nabla F^{ext} (X_s)- \nabla F^{int}(X_s),  n(X_s) \rangle  d\ell^M_s,
\end{align*}
\end{proposition}
\begin{proof}
    \begin{enumerate}
   \item[i)] Set $F_i(x)= \pi_i(x)F(x)$ for $j \in \lbrace 0,1 , \dots , m \rbrace$. 
Observe for $i \in \lbrace 1, \dots ,m \rbrace, \  F_i $ is twice continuously differentiable in the closure of the sets 
$$\lbrace x \in D, \ b_i(x^{-j^i})<x_{j^i} \rbrace , \quad  \lbrace x \in D, b_i(x^{-j^i})>x_{j^i} \rbrace . $$
Moreover  
$$M_i \subset \lbrace x \in D , \ b_i (x^{-j^i})=x_{j^i} \rbrace .$$
  
    \item[ii)] We can apply to each $F_i$ Peskir's change of variable.
 \begin{align}\label{eq:coordinates}
&F_i(X_t) \nonumber \\&=  F_i(X_0) \nonumber \\ &
+ \frac{1}{2} \sum_{r=1}^d \int_0^t \left( \frac{\partial F_i}{\partial x_r}(X^1_s, \dots, X^{j^i}_s+, \dots, X^d_s) \nonumber + \frac{\partial F_i}{\partial x_r}(X^1_s, \dots, X^{j^i}_s-, \dots, X^d_s) \right) dX^r_s \\ & + \frac{1}{4} \sum_{r,k=1}^d \int_0^t \left( \frac{\partial^2 F_i}{\partial x_r \partial x_k}(X^1_s, \dots, X^{j^i}_s+, \dots, X^d_s) \right. \nonumber \\ & \left. \hspace{15mm}+\frac{\partial^2 F_i}{\partial x_r \partial x_k}(X^1_s, \dots, X^{j^i}_s-, \dots, X^d_s)\right)  \, d\langle X^r, X^k \rangle_s \nonumber \\
&+ \frac{1}{2} \int_0^t \mathbf{1}_{(X^{j^i}_s = b_i(X^{-j^i}_s))} \left( \frac{\partial F_i}{\partial x_{j^i}}(X^1_s, \dots, X^{j^i}_s+, \dots, X^d_s) \right. \nonumber \\ & \left. \hspace{40mm}- \frac{\partial F_i}{\partial x_{j^i}}(X^1_s, \dots, X^{j^i}_s-, \dots, X^d_s) \right) d\ell^{b_i}_s(X) 
\end{align}
Notice $F_0 \in C^2(\mathbb{R}^d)$, so it follows the conventional It\^o formula.
\item[iii)] Now, first observe that in the first and second lines of \eqref{eq:coordinates}, the functions averaged are equal except for a set of Lebesgue measure zero. Second, by taking the sum in $i$ and using $\sum^m \pi_i =1$ in \eqref{eq:coordinates}: 

 \begin{align}\label{eq:coordinates2}
&F(X_t)   \nonumber \\
&=F(X_0)+ \sum_{r=1}^d \int_0^t  \frac{\partial F}{\partial x_r}(X^1_s , \dots, X^d_s) \  dX^r_s 
+ \nonumber \\ & \frac{1}{2}  \sum_{r,k=1}^d \int_0^t  \frac{\partial^2 F}{\partial x_r \partial x_k}(X^1_s,  \dots, X^d_s)  \ d\langle X^r, X^k \rangle_s \nonumber  \\
&+ \sum_{i=1}^m\frac{1}{2} \int_0^t \mathbf{1}_{(X_s^{j^i}=b_i(X_s^{j^i-}))} \left( \frac{\partial F_i}{\partial x_{j^i}}(X^1_s, \dots, X_s^{j^i}+, \dots, X^d_s) \right. \nonumber \\ & \left. \hspace{30mm} - \frac{\partial F_i}{\partial x_{j^i}}(X^1_s, \dots, X_s^{j^i}-, \dots, X^d_s) \right) d\ell^{b_i}_s(X) 
\end{align}

\item[iv)]
To study the last term in \eqref{eq:coordinates2}, due to $\pi_i$ being  differentiable and $F$ continuous at the $M$, we apply the product rule (for the left and right partial derivates separately):
\begin{multline}\label{eq:changeofvariablesjump}
\frac{\partial F_i}{\partial x_{j^i}}(X^1_s, \dots, X^{j^i}+, \dots, X^d_s) - \frac{\partial F_i}{\partial x_{j^i}}(X^1_s, \dots, X^{j^i}-, \dots, X^d_s) =\\
\pi_i(X_s) \left(\frac{\partial F}{\partial x_{j^i}}(X^1_s, \dots, X^{j^i}+, \dots, X^d_s) - \frac{\partial F}{\partial x_{j^i}}(X^1_s, \dots, X^{j^i}-, \dots, X^d_s)\right) 
\end{multline}

\item[v)]
Let 
\begin{multline*}
p_i(x_1, \dots,x_{j^i-1},x_{j^{i-1}},\dots x_d):=\\(x_1, \dots,x_{j^i-1},b_i((x_1, \dots,x_{j^i-1},x_{j^{i}+1},\dots x_n)),x_{j^{i}+1},\dots x_d) 
\end{multline*}
which is well defined in all $\mathbb{R}^{d-1}$. We have:
\begin{equation*}
    F^{ext}(p_i(x^{-j^i})) = F^{int}(p_i(x^{-j^i})) , \qquad
         \nabla \left( F^{ext} \circ p_i \right) = \nabla \left( F^{int} \circ p_i \right).
\end{equation*}
This implies
\begin{equation*}
    \nabla_{x^{-j^i}} F^{ext} + \frac{\partial F^{ext}}{\partial x_{j^i}} \nabla_{x^{-j^i}} b_i = \nabla_{x^{-j^i}} F^{int} + \frac{\partial F^{int}}{\partial x_{j^i}} \nabla_{x^{-j^i}} b_i.
\end{equation*}
Here $\nabla_{x^{-j^i}} F^{ext} \in \mathbb{R}^{d-1}$ is the vector obtained by eliminating the $j^i$ coordinate of $\nabla F^{ext}$ (the same for $b_i$ and $F^{int}$).

\begin{equation*}
    \left( \nabla_{x^{-j^i}} F^{ext} - \nabla_{x^{-j^i}} F^{int}\right) = - \left( \frac{\partial F^{ext}}{\partial x_{j^i}} - \frac{\partial F^{int}}{\partial x_{j^i}} \right) \nabla_{x^{-j^i}} b_i.
\end{equation*}

So
\begin{multline*}
\nabla F^{ext}- \nabla F^{int} \\= \left( \frac{\partial F^{ext}}{\partial x_{j^i}} - \frac{\partial F^{int}}{\partial x_{j^i}} \right) \left(-\frac{\partial b_i}{\partial x_1},\dots ,-\frac{\partial b_i}{\partial x_{j^i-1}},1 , -\frac{\partial b_i}{\partial x_{j^i+1}}, \dots ,-\frac{\partial b_i}{\partial x_{d}} \right)
\end{multline*}

For every $x \in M \cap B_i$:
\begin{multline}\label{eq:masterequation}
\langle \nabla F^{ext} (x)- \nabla F^{int}(x),  n(x) \rangle \left(\sqrt{1+ \sum_{r \neq j^i}\left(\frac{\partial b_i}{\partial x_r}\right)^2 } \right)^{-1} \\ = -\left( \frac{\partial F^{ext}}{\partial x_{j^i}} - \frac{\partial F^{int}}{\partial x_{j^i}} \right) sign\left(\frac{\Psi_i^d (x_1,\dots , x_{j^i-1},b_i(x_{j^i-}),x_{j^i+1}, \dots ,x_d)}{\partial x_{j^ i}} \right) 
\end{multline}

\item[vi)] We now observe, that if 
$$sign\left(\frac{\Psi_i^d (x_1,\dots , x_{j^i-1},b_i(x_{j^i-}),x_{j^i+1}, \dots ,x_d)}{\partial x_{j^ i}} \right) =1,$$
according to our Assumption \ref{A:Multidimensionalsetting} ii), we have for $x \in M:$

$$\left( \frac{\partial F^{ext}}{\partial x_{j^i}} - \frac{\partial F^{int}}{\partial x_{j^i}} \right)=-\left(\frac{\partial F}{\partial x_{j^i}}(x_1, \dots, x_{j^i}+, \dots, x_d) - \frac{\partial F}{\partial x_{j^i}}(x_1, \dots, x_{j^i}-, \dots, x_d)\right) .$$
On the other hand the sign is $-1$
$$ \left( \frac{\partial F^{ext}}{\partial x_{j^i}} - \frac{\partial F^{int}}{\partial x_{j^i}} \right)=\left(\frac{\partial F}{\partial x_{j^i}}(x_1, \dots, x_{j^i}+, \dots, x_d) - \frac{\partial F}{\partial x_{j^i}}(x_1, \dots, x_{j^i}-, \dots, x_d)\right) .$$
In both cases we get in \eqref{eq:masterequation}:

\begin{multline}\label{eq:masterequation2}
\langle \nabla F^{ext} (x)- \nabla F^{int}(x),  n(x) \rangle \left(\sqrt{1+ \sum_{r \neq j^i}\left(\frac{\partial b_i}{\partial x_r}\right)^2 } \right)^{-1} \\ = \frac{\partial F}{\partial x_{j^i}}(x_1, \dots, x_{j^i}+, \dots, x_d) - \frac{\partial F}{\partial x_{j^i}}(x_1, \dots, x_{j^i}-, \dots, x_d) . 
\end{multline}

\item[vii)]Finally, using \eqref {eq:masterequation2}, we rewrite \eqref{eq:coordinates2}
 \begin{align*}
&F(X_t) = F(X_0)   \\
&+  \sum_{r=1}^d \int_0^t  \frac{\partial F}{\partial x_r}(X^1_s, \dots,  X^d_s)   dX^r_s \nonumber \\ & + \frac{1}{2} \sum_{r,k=1}^d \int_0^t   \frac{\partial^2 F}{\partial x_r \partial x_k}(X^1_s, \dots,  X^d_s) \, d\langle X^r, X^k \rangle_s \nonumber \\
&+ \sum_{i=1}^m\frac{1}{2} \int_0^t \pi_i(X_s)\mathbf{1}_{(X_s^{j^i}=b_i(X_s^{j^i-}))}\frac{ \langle \nabla F^{ext} (X_s)- \nabla F^{int}(X_s),  n(X_s) \rangle } {\sqrt{1+ \sum_{r \neq j^i}\left( \frac{\partial b_i(X^{-j^i}_s)}{\partial x_r}\right)^2 }  }d\ell^{b_i}_s(X),
\end{align*}
which concludes the proof.
\end{enumerate}

\end{proof}
\begin{remark}
    Notice that the extension chosen for $\varphi$ and $b_i$ does not affect the formula \ref{P:CHANGEOFVARIABLE!}
\end{remark}
 Due to the fact $b_1, \dots, b_n$ do not depend on $F$ we can conclude: 
\begin{corollary}
The random measure:
$$
 \sum_{i=0}^m \pi_i(X_s)\mathbf{1}_{(X_s^{j^i}=b_i(X_s^{j^i-}))} \left(\sqrt{1+ \sum_{r \neq j^i}\left(\frac{\partial b_i(X^{-j^i}_s)}{\partial x_r}\right)^2 } \right)^{-1}d\ell^{b_i}_s(X)
$$
does not depends $\P_{x_0}$ almost surely on the decomposition chosen in \ref{D:partition} (thus neither $d\ell^M$). 
\end{corollary}
\begin{remark}
 For every continuous function $C: \mathbb{R}^n \rightarrow \mathbb{R}$ , we have $\int_0^tC(X_s)d\ell^M_s$ is a continuous process. 
\end{remark}

\subsection{Construction of equilibrium}

\begin{definition}\label{D:multidimensionalCandLambda}
As in the one-dimensional case, we define:
\begin{align*}
       &C: M \rightarrow \mathbb{R}, \  C(x)=  \frac{\langle \nabla g(x)-\nabla (V^M)^{int}(x) , \ n(x)\rangle }{2(N-1)g(x)}  \\
       &  \Gamma_t=  \int_0^t q_0(X_s)\mathbf{1}_{X_s \notin B} \ ds + \int_0^t C(X_s) d \ell^M_s  .
      \end{align*}   
\end{definition}
\begin{lemma}\label{L:Maximumprinciplenormal}
    The function $C$ is  non-negative.
\end{lemma}
\begin{proof}
   Take $W(x)=V^M(x)-g(x) \geq 0 $, defined in $\overline{B}$. Observe $W(x)=0$ for all $x \in M$. Therefore, for a fixed $x_0 \in M$, we have  $-\frac{\partial W^{int} (x_0)}{\partial n(x_0)} \geq 0$, which implies $$\langle \nabla (V^M)^{int}(x_0)- \nabla g(x_0),n(x_0) \rangle \leq 0.$$  
\end{proof}

\begin{lemma}\label{L:localmartMULTIDIMENSIONAL}
The process $Y_t = V^M (X_t) e^{-rt -  (N-1)\Gamma_t}$ is a non-negative, local martingale (in both $\lbrace \mathcal{F}_t \rbrace_{t \geq 0} , \  \lbrace \cG_{t} \rbrace_{t \geq 0}$  filtrations) and $$J_i(x,\tau^q_{i,C},\tau^q_{i^-,C})=\E_x Y_{\tau_{C}^q}e^{(N-1)\Gamma_{\tau^q_C}}=Y_0=V^M(x).  $$
\end{lemma}

\begin{proof}
  The proof if similar to Proposition \ref{P:onedimensionalreachability}. 
  As in the one dimensional case, we have:
 $$\mathcal{L}(\log V^M)(x)=\frac{\mathcal L V^M(x)}{V^M(x)}- \frac{\vert \vert   \nabla (\log V^M)(x) \cdot \sigma(x) \vert \vert^2 }{2}, \ x \notin M,  \quad \mathcal{L}V^M(x)=rV^M(x) , \ x \in B .  $$ 
Moreover, due to Proposition \ref{P:CHANGEOFVARIABLE!}, we have

 \begin{align*}
\log V^M(X_t) &= \log V^M(X_0)  +   \int_0^t \left( \nabla (\log V^M(X_s)) \cdot \sigma(X_s)   \right)  \nonumber  dW_s \\
&+  \int_0^t \frac{\mathcal{L}(V^M)(X_s)}{V(X_s)}  ds -\frac{1}{2}\int_0^t \vert \vert \nabla(\log V^M)(X_s) \cdot \sigma(X_s) \vert \vert^2  ds  \\ & + \frac{1}{2} \int_0^t \left\langle \frac{\nabla (V^M)^{ext} (X_s)- \nabla (V^M)^{int}(X_s)}{V^M(X_s)},  n(X_s) \right\rangle  d\ell^M_s.
\end{align*}

So we can get again:

$$Y_t=V^M(x)\mathcal{E}\left( \int_0^{\cdot}  (\nabla (\log V) ) (X_s) \cdot \sigma(X_s) \,  dW_s  \right)_t, $$
and, due to Assumptions \ref{A:Multidimensionalsetting} we have
\begin{equation}\label{eq:multidimensionalreachability}
    V^M(x)=\E_x Y_0=\E_x Y_{\tau_{C}^q}=J_i(x,\tau^q_{i,C},\tau^q_{i^-,C}).  
 \end{equation}

\end{proof}

\begin{lemma}\label{L:Multidimensionaldifference}
For every $x \in B$ it holds
 $$V^M(x)-g(x)=\E_x \int_0^{\tau_{B^c}} (N-1)q_0(X_s)g(X_{s})e^{-r s} ds.$$
\end{lemma}

\begin{proof}
Observe $W:=V^M-g$ satisfies:
\begin{align*}
 &(\mathcal{L}-r)W(x)=-(N-1)q_0(x)g(x) , \ \text{for all } x \in B 
 & W(x)=0 \ \text{for all } x\notin B
\end{align*}
which is also satisfied by $ x \rightarrow \E_x \int_0^{\tau_{B^c}} (N-1)q_0(X_s)g(X_{s})e^{-r s} ds$ (the solution is unique due to $\overline{B}$ being compact) .
\end{proof}

Finally, we have enough tools to prove Theorem \ref{T:MULTIDIMENSIONALEQUILIBRIUM}.

\begin{proof}[Proof of Theorem \ref{T:MULTIDIMENSIONALEQUILIBRIUM}]
For statement 1, observe i) and ii) were proved in Lemmas 
\ref{L:localmartMULTIDIMENSIONAL} and \ref{L:Multidimensionaldifference}. For iii) observe,  from  \eqref{eq:aggregatekilling2} (using $\Gamma_t$ is an increasing continuous function), we get
 \begin{multline}\label{eq:conditionalexpectationkillingnoabscontMULTIDIMENSIONAL}
\E_x \left( \mathbf{1}_{\tau < \tau_{i^-,C}^q } \vert \mathcal{G}_{\tau}^i \right) \\ = \exp \left(- \int_0^{\tau}(N-1)q(X_s) \mathbf{1}_{X_s\notin B}ds -\int_0^\tau (N-1)C(X_s)d\ell^{M}_{s} \right).     
\end{multline}
Second, we know $Y_t = e^{-rt - \Gamma_t (N-1) }V^M (X_t)$ is a non-negative, local martingale. Therefore, we proceed as the proof of converse Theorem \ref{T:onedimensionalOneinterval} and use \eqref{eq:multidimensionalreachability} to get:

\begin{equation*}
J_i(x;\tau,\tau_{i^-,C}^q)= 
\E_x\!\left(
e^{-r\tau}g(X_\tau)\,
\E_x\!\left(\ind{\tau<\tau_{i^-,C}^q}\mid \cG_\tau^i\right)
\right) =
\E_x Y_\tau \leq \E_x Y_0=V^M(x) .
\end{equation*}
Therefore $J_i(x,\tau,\tau_{i^-,C}^q) \leq V^{M}(x)$, thus concluding the proof of statement 1. \\
For statement 2, observe first we cannot use the same arguments and the proof of \ref{T:onedimensionalOneinterval} because in that case $C$ was constant. In this case we use the fact we assumed $V \in C(D)\cap C^2(B) \cap C^2 (D-B) .$
Due to Lemma \ref{L:Charactersticoperatorinrandomizationzone}, we have for $x \notin B$
$$\hat q V=\hat q g, \ (\mathcal{U}-r)V=\hat q V.  $$
Therefore $\hat q=q_0$ in $B^c$, thus $q=\hat q$.
 Now, as $V $ is twice continuously differentiable in the complement of $B$ we can substitute $\mathcal{U}$ by $\mathcal{L}$. Thus $V^M$ and $V$ solve inside $B$ the same elliptic equation with same boundary condition, thus they are equal (again, see \cite[VI, Thrm. 6.14]{GILBRADTRUDINGER}). Finally, to study the local times, we can apply Proposition \eqref{P:CHANGEOFVARIABLE!} to get a similar result as \eqref{eq:martingalestochasticspecial}, this allows us to conclude
        $$\int_0^{t \wedge \tau_{i,C}^q} \hat C(X_s)d\ell^M_s=\int_0^{t \wedge \tau_{i,C}^q} C(X_s)d\ell^M_s .$$
 because $\ell^M_s$ is a non-negative measure. For a fixed $u >0$ take
$_{u}\tau:= \inf \lbrace t, \Gamma_t=u \rbrace   $  and conditioning to $\sigma (E_i) $ we get:
$$ \int_0^\infty e^{-u}
\left\vert\int_0^{t \wedge _{u}\tau} (\hat C(X_s)-C(X_s))d\ell^M_s \right\vert du=0. 
$$
 Using  $_u\tau   \uparrow \infty $ when $u \to \infty$, we conclude for all $x \in D, \ t>0$
$$\left\vert\int_0^{t } (\hat C(X_s)-C(X_s))d\ell^M_s \right\vert =0, \ \P_x \ a.s.$$
 
\end{proof}

\section{Examples}\label{S:examples}

\subsection{Three-dimensional Brownian motion with continuous killing density.}\label{S:subsectionExampledensitykilling}
In this case we take $$ X_t=(X^1_t,X^2_t,X^3_t)=(\sigma_1 W^1_t ,\sigma_2W^2_t,\sigma_3W^3_t) \in \mathbb{R}^3,$$ where $\lbrace W^1_t \rbrace_{t \geq 0}, \ \lbrace W_t^2\rbrace_{t \geq 0}, \ \lbrace W^3_t \rbrace_{t \geq 0} ,$ are three independent standard brownian motions, all the coefficients are constants and $\lbrace \mathcal{F}_t \rbrace$ is the completion of the sigma-algebra generated by them. In this setting:
\begin{itemize}
    \item the function $g(x)=e^{\vert \vert x \vert \vert^2}$ and the discount is $r>0$ with $N$ players.
    \item We need a constant $K>0$ such that:
    \begin{multline}\label{eq:exampleconditionabsolute}
            (\mathcal{L}g-rg)(x)=\left(\left(\sum_{i=1}^3  (1+2x_i^2)  \sigma_i  \right)   -r \right)e^{\vert \vert x \vert \vert^2}\\ \geq K\vert \vert (x_1 \sigma_1, x_2 \sigma_2, x_3 \sigma_3) \vert \vert^2, \ \text{ for all } x \in \mathbb{R}^3. 
             \end{multline}
   
    \item Thus, to get an equilibrium with value $g$ generated by $q_0$, it is enough (due to the fact $ (\log \nabla g)\sigma$ grows lineary in each coordinate):
    $$\sigma_1 +\sigma_2+\sigma_3-3> 0.$$
\end{itemize}    

\subsection{Three-dimensional Brownian motion with randomization outside a sphere.}\label{S:subsectionExamplerandomizingoutisdecompact}
We show that we can get an equilibrium even when equation \eqref{eq:exampleconditionabsolute}, does not holds, that is $r>3$. Assume we are in a particular case of the previous subsection \ref{S:subsectionExampledensitykilling} where $\sigma_i=1, \ i\in \lbrace 1,2,3 \rbrace$ but we can allow $r > 3$. We choose $M=S_R^2$, that is the sphere of radius $R$ centered at zero and denote $B_R$ the ball with boundary $S_R^2$. It is clear that $M$ satisfies the regularity conditions of \ref{A:Multidimensionalsetting}.  Observe that \eqref{eq:exampleconditionabsolute}
holds for all $x \in \R^3$ such that $$\vert \vert x \vert \vert^2 \geq \frac{r-\sigma}{2}. $$
Therefore  we choose $B=B_R$ (the non-randomization zone ) with $R \geq\frac{r-\sigma}{2} $
\begin{itemize}
    \item The function $q_0 \mathbf{1}_{x \notin B} \geq 0$.
    \item Conditions $i),ii),iii) $ and $i)$ of Assumptions \ref{A:Multidimensionalsetting} are satisfied.
    \item Denoting $\tau_{i,C}^q$ as in Theorem \ref{T:MULTIDIMENSIONALEQUILIBRIUM}, we get an equilibrium with value $e^{R ^2} \E_x e^{-r\tau_{B^c}} $ if assumption v) of \ref{A:Multidimensionalsetting}  also holds.
\end{itemize}

We need then to find $R>0$ such that 
\begin{equation}\label{eq:exampleremainingcondition}
e^{R^2}\E_x e^{-r \tau_{B_R^c}}- e^{\vert \vert x \vert \vert^2}=  \E_x \int_0^{\tau_{B_R^c}}(\mathcal{L}-r)g(X_s) e^{-rs} ds \geq 0, \  \vert \vert x \vert \vert \leq R.  
\end{equation}
In this case, this expression is equal to (see \cite[page 339]{borodinsalminem2002})
$$e^{\vert \vert x \vert \vert^2} \left(\frac{H(R)}{H(\vert \vert x \vert \vert  )} -1\right),  \ H(y):= \frac{y}{\sinh (y \sqrt{2r})} e^{y^2},  \ 0 \leq y \leq R. $$
Here $H(0)$ is understood as its limit when $y$ goes to zero. In other words, we need to find a radius $R$ such that $H(R) \geq H(y), \ 0 \leq y \leq R$. This is done in the following straightfoward way: 
\begin{itemize}
    \item For $r \leq 3$, the function $H$ is always increasing (which coincides with our previous analysis but is not the case of this subsection).
    \item For $r>3$, the function $H$ (defined on the non-negatives) decreases until it reaches a minimum at an unique positive point $y_0$ satisfying the equation
    $$ r= \frac{\displaystyle 2r y_0^2 \sinh(\sqrt{2r}y_0)  }{\displaystyle \sqrt{2r} \cosh(\sqrt{2r}y_0) -\sinh(\sqrt{2r}y_0)} .$$
    \item Thus we simply have to choose a number $R>0$ such that $H(R) \geq H(0)=(2r)^{-\frac{1}{2}}$. In particular, there is a unique solution to the equation
    $$ \frac{R e^{R^2}}{\sinh (R \sqrt{2r})} = \frac{1}{\sqrt{2r}}. $$
    So by taking a radius equal or bigger than this solution, statement v) will hold.
\end{itemize}

\subsection{Randomization in one dimension}\label{S:examplenoncooperative} Assume $d=1,$
fix $r>0$ and $N>1$ and $g(x)=e^{\alpha x}$ with $\alpha>0$. Consider a diffusion  in $D \subset \mathbb{R}$ without explosion in finite time almost surely with $\mu$ and $\sigma$ as in Definition \ref{D:diffusion}.
Moreover, assume there is a fixed $M>0$
$$\sigma^2(x) \leq M(1+ x^2 ), \ \text{ for all } x\in D  .$$
Now, any $\tau^{q}_{i,I}, \ i=1,\dots N$   defined as \eqref{eq:badequilibrium}, with  kinks as \eqref{eq:kinksC} will be an equilibrium as long 
as
\begin{itemize}
    \item 
$
\displaystyle\int_0^{\infty} \mathbf{1}_{X_s \in B^c}  =\infty, \ \ \P_x \ a.s \text{ for all } x \in D.  
$
\item
For the process $\hat X$ as weak solution solution of
$$ d\hat X_t= \sigma(X_t)dW_t+ (\mu(X_t)+\mathbf{1}_{X_t \notin B} \alpha\sigma(X_t) )dt, $$
it holds
$$ 
\int_0^{\infty} \mathbf{1}_{\hat X_s \in B^c}  =\infty, \ \ \P_x \ a.s \text{ for all } x \in D.  
$$
\item  $\inf_{x \notin B}\lbrace \frac{\displaystyle\alpha^2}{\displaystyle 2}\sigma^2(x)+\alpha \mu(x) -r\rbrace >0$.

\item Let $(a,b)$ be a maximal connected component of $B$, it holds for every $x \in (a,b)$
$$ e^{\alpha a}\E_x \left( e^{-r \tau_{(a,b)^c}} \mathbf{1}_{X_{\tau_{(a,b)^c}}=a} \right)   + e^{\alpha b}\E_x \left( e^{-r \tau_{(a,b)^c}} \mathbf{1}_{X_{\tau_{(a,b)^c}}=b} \right) \geq e^{\alpha x}.$$
Notice this condition is equivalent to iii) of Assumption \ref{A:onesidedonedimensional} (in this case it can be written explicitly with the fundamental solutions).
\end{itemize}

\subsection{Randomization under explosive change of measure}
In this one-dimensional setting  $\sigma(x)(\log g(x))'$ does not grows linearly so we can only use absolutely continuous randomization. To be more specific, assume $W_t$ is a one dimensional Brownian motion, $D=(0,\infty)$ 
$$dX_t =dt+X_t\sqrt{2}  dW_t, \ g(x)=e^{x^3+x}, \ r<1.$$
We have
\begin{align*}
    &\frac{ (\mathcal{L}-r)g(x)}{(N-1)g(x)}=\frac{1+3x^2+   6x^3+x^2(3x^2+1)^2-r}{N-1} ,\\
&\sigma(x)(\log g(x))'= (x^2\sqrt{2}) (3x^2+1)   
\end{align*}

So, we are under the hypotheses of Theorem \ref{T:Admissibledensity} and $q_0$ generates an admissible density with value $g(x)$.

\section{Funding}
This work was supported by the Deutsche Forschungsgemeinschaft (DFG, German Research Foundation) – project number 553381018.

\section{Declaration of generative AI-assisted technologies in the manuscript preparation process}
Statement: During the preparation of this work, between May and June of 2026, ChatGPT (OpenAI, free version) and Google Gemini (free version) were used to:
\begin{itemize}
    \item Check stochastic integration by parts in \eqref{eq:usefullocalmartingale}.
    \item Audit the equalities  $\mathcal{L}\log V^I=  \frac{\mathcal{L}V^I}{V^I}- \frac{((\sigma \log V^I) ')^2}{2} $ and  $\mathcal{L}V^I(x)=rV^I(x)$ on page 13, line -2.
    \item Audit product rule in equation \eqref{eq:changeofvariablesjump}.
    \item Audit the proof of Lemma \ref{L:Maximumprinciplenormal} .
\end{itemize}
Moreover, Google Gemini (free version), ChaGPT (free version) along with Google search engine, were used to search for references.

\bibliographystyle{plain}

\bibliography{cas-refs}

\end{document}